\documentclass[11pt,reqno]{amsart}

\usepackage[T1]{fontenc}
\usepackage{lmodern}
\usepackage{microtype}
\usepackage{amsmath,amssymb,amsfonts,amsthm,amscd,mathtools}
\usepackage{mathrsfs}
\usepackage{graphicx,epsfig}
\usepackage[all,cmtip,poly]{xy}
\usepackage{a4wide}
\usepackage{color,comment}
\usepackage{enumitem,booktabs,array}
\usepackage{tikz}
\usepackage{abraces}
\usetikzlibrary{arrows.meta,calc,decorations.pathreplacing,positioning}
\usepackage[bookmarksopen,bookmarksdepth=2,hidelinks]{hyperref}
\usepackage[nameinlink,noabbrev]{cleveref}
\usepackage{tikz-cd}
\allowdisplaybreaks
\numberwithin{equation}{section}

\renewcommand\setminus{\smallsetminus}
\renewcommand\mathbb{\mathbf}

\theoremstyle{plain}
\newtheorem{theorem}{Theorem}[section]
\newtheorem{proposition}[theorem]{Proposition}
\newtheorem{lemma}[theorem]{Lemma}
\newtheorem{corollary}[theorem]{Corollary}

\theoremstyle{definition}
\newtheorem{defi}[theorem]{Definition}
\newtheorem{notation}[theorem]{Notation}
\newtheorem{assumption}[theorem]{Assumption}

\theoremstyle{remark}
\newtheorem{remark}[theorem]{Remark}

\newmuskip\pFqmuskip
\newcommand*\pFq[6][8]{%
  \begingroup
  \pFqmuskip=#1mu\relax
  \mathcode`\,=\string"8000
  \begingroup\lccode`\~=`\,
  \lowercase{\endgroup\let~}\pFqcomma
  {}_{#2}F_{#3}{\left[\genfrac..{0pt}{}{#4}{#5};#6\right]}%
  \endgroup
}
\newcommand{\pFqcomma}{\mskip\pFqmuskip}

\def\Tr{\mathrm{Tr}}
\def\F{\mathbf{F}}
\def\Z{\mathbf{Z}}

\def\Hom{\mathrm{Hom}}
\def\R{\mathbf{R}}

\def\Q{\mathbf{Q}}

\def\GL{\mathrm{GL}}

\def\C{\mathbf{C}}
\def\P{\mathbf{P}}

\newif\iffinalrun
\finalruntrue
\iffinalrun
  \newcommand{\need}[1]{}
  \newcommand{\mar}[1]{}
\else
  \newcommand{\need}[1]{{\tiny *** #1}}
  \newcommand{\mar}[1]{\marginpar{\raggedright\tiny #1}}
\fi

\def\Gal{\mathrm{Gal}}

\def\Jac{\mathrm{Jac}}

\def\End{\mathrm{End}}

\def\diag{\mathrm{diag}}

\def\H{\mathbf{H}}

\newcommand{\OO}{\mathcal O}
\newcommand{\OF}{\mathcal O_F}
\newcommand{\OFz}{\mathcal O_{F_0}}
\newcommand{\Nm}{\operatorname N}

\newcommand{\val}{\operatorname{val}}

\newcommand{\leg}[2]{\left(\frac{#1}{#2}\right)}
\newcommand{\fp}{\mathfrak p}

\title{Infinitely many primes of basic reduction for some abelian sixfolds}
\author{Enoch Guo}

\date{}

\begin{document}
\begin{abstract}
    Let $E$ be an elliptic curve defined over a number field with at least one real embedding. Elkies proved, by a Euclid--style argument, that $E$ has infinitely many primes of supersingular reduction. Li, Mantovan, Pries, and Tang later extended this result to the family of smooth projective curves with affine equation $C_t: y^m= x(x-1)(x-t)$ for $m=5$, showing that the Jacobians of these curves have basic reduction at infinitely many primes. In this paper, we obtain the same result for the family where $m=7$. Note that while we adapt closely the methods of Li--Mantovan--Pries--Tang, we are able to retain our result not just for curves over $\Q$ but for curves defined over a number field with at least one real embedding (subject to a mild technical condition), much in the spirit of Elkies's original proof. We also establish (under GRH) an asymptotic lower bound for the number of these basic primes.
\end{abstract}

\maketitle
\tableofcontents

\section{Introduction}
In \cite{elkies}, Elkies showed that every elliptic curve over $\Q$ has infinitely many primes of supersingular reduction, a result he later extended to elliptic curves over real number fields as well \cite{realnumberfields}. Elkies's theorem has been generalized in various directions, for example, by Li, Mantovan, Pries, and Tang who prove that the Jacobians of a certain family of genus 4 curves have infinitely many primes of basic reduction \cite{LMPT}. The main theorem we prove in this paper is an extension of theirs to certain curves of genus 6, and can be stated as follows. 

\begin{theorem}\label{thm:main}
    Let $C_t$ be a smooth projective genus $6$ curve with an affine equation of the form \begin{equation}\label{family}
        C_t: y^7=x(x-1)(x-t),
    \end{equation}
    and let $J(t):=(t^2-t+1)^3/t^2(t-1)^2$ be its Klein $J$-function. Suppose that $C_t$ is defined over a number field $k$ with at least one real embedding $\iota:k\hookrightarrow \R$ such that $\iota(J(t))<27/4$. Then $\Jac(C_t)$ has basic reduction at infinitely many finite primes of $k$.
\end{theorem}

\subsection{Background}
For a more comprehensive treatment of the background and the proof strategy, we refer the reader to \cite[\S1.1-1.4]{LMPT}. Broadly speaking, in this higher genus setting, much less is known about primes of supersingular reduction, and for a curve whose Jacobian lacks complex multiplication, the expectation is that such primes are rare, so cases where this set of primes is infinite are of some interest.

What makes the problem tractable in our case is that the curves in the family \eqref{family}, which we denote by \(M[17]\), arise as cyclic covers of \(\mathbb{P}^1\), whose deck transformations induce an action of \(\mathbb{Z}[\zeta_7]\) on their Jacobians, giving an embedding \(\mathbb{Q}(\zeta_7)\hookrightarrow \mathrm{End}^0(\Jac(C_t))\) into the geometric endomorphism algebra after tensoring with $\Q$. This cyclotomic action, together with the compatible principal 
polarization and the prescribed signature, determines a PEL-type 
moduli problem, and the corresponding Torelli image is open and 
dense in a unitary Shimura curve \(\mathrm{Sh}\) (see \cite[Lemma 2.4]{LMPT}). Building on \cite{LMPT}, we use the 
Newton stratification of the special fibers of \(\mathrm{Sh}\) at primes of good reduction to characterize basic reduction, the 
appropriate generalization of supersingular reduction in this 
setting (see \cite[\S2.5, Example 2.7]{LMPT} for a definition). By studying CM points on $\mathrm{Sh}$ with complex 
multiplication by fields of the form 
$\Q(\zeta_7)(\sqrt{-\ell})$, where $\ell$ is a suitably chosen rational auxiliary prime, and computing the Newton polygons of 
their reductions using the Shimura--Taniyama formula, 
we relate basic reduction at these points to the splitting 
behavior of primes in $\Q(\sqrt{-\ell})$. Quadratic reciprocity translates our problem into finding primes $p$ that are quadratic nonresidues modulo $\ell$, and at which the given point of $\mathrm{Sh}$ and a CM point have the same geometric reduction.

It is at this point that we find ourselves within the 
familiar regime of Elkies's proof. Assume for a contradiction 
that there are only finitely many primes of basic reduction, 
and choose $\ell$ such that each of these primes is a 
quadratic residue modulo $\ell$. To replicate the Euclid-style 
argument, we need to establish two properties of the class 
polynomials associated with the CM points: (i) the norm of such a polynomial evaluated at $J(t)$ is negative, and (ii) this norm is a square mod $\ell$. We obtain the former through equidistribution of real CM points and the latter through a local analysis of CM cycles in $M[17]$ modulo $\ell$. Since $-1$ is a quadratic nonresidue modulo $\ell$, the norm must have a prime divisor that is either equal to $\ell$ or a quadratic nonresidue modulo $\ell$, producing a new prime of basic reduction, yielding the contradiction.

\begin{remark}[Comparison to \cite{LMPT}]
    One feature of note in the statement of our theorem is that it holds for curves defined over arbitrary real number fields $k$ (by which we mean that $C_t$ admits a model over $k$; equivalently, by \cite[Lemma 2.2]{LMPT}, $J(t)\in k$), in contrast to \cite{LMPT}, who prove their result over $\Q$ and $\Q(\sqrt{5})$ only. While our proof mirrors theirs closely, this is ultimately coming down to a fortuitous coincidence, as we will see: since the degree of the maximal totally real subfield of our CM field is odd rather than even, we may choose inert \emph{rational} auxiliary primes $\ell$ for which $-1$ is a quadratic \emph{nonresidue} modulo $(\ell)$, thereby recovering the contradiction at the heart of Elkies' original argument. Working with a rational auxiliary parameter simplifies various aspects of the proof, in particular, this allows for us to circumvent several of the local computations in \cite[\S9]{LMPT} by a different more elementary approach to proving the requisite square congruences for the class polynomials.
\end{remark}

\subsection{Organization}
In Section~\ref{sec:CM-uniqueness}, we prove uniqueness of real CM points associated with the CM orders in $E = \mathbb{Q}(\zeta_7)(\sqrt{-\ell})$, for rational primes $\ell$ satisfying suitable arithmetic conditions, and determine sufficient conditions for their basic reduction. In Section~\ref{sec:triangle}, we show the existence of these real CM points by using the complex uniformization of $\mathrm{Sh}$ via the triangle group $\Delta(2,3,14)$ to relate their existence to the representability of $\ell$ by certain quadratic forms. Expressing these forms as relative norms, we obtain sufficient conditions for representability in terms of the splitting of $\ell$ in auxiliary number fields. In Section~\ref{sec:equidistribution}, we use equidistribution to prove the density of these real CM points using a theorem of Hecke, while imposing additional splitting conditions on $\ell$ required for the final argument. In Section~5, we study the reduction of CM cycles modulo $\ell$ to prove square congruences for their associated class polynomials. Finally, in Section~6, we combine these ingredients with a norm argument and quadratic reciprocity to show the main theorem via an analogue of Elkies' \emph{reductio ad absurdum} argument. Under GRH for Hecke $L$-functions, we also obtain a distribution result for basic primes in Section~\ref{sec:FM}.

\section{Uniqueness of real CM points}\label{sec:CM-uniqueness}
Throughout the paper, let $\zeta=\zeta_7=e^{2\pi i/7}\in\C$, let $\theta=\zeta+\zeta^{-1}$, and consider $F=\Q(\zeta)$, which is a CM field over $\Q$ with maximal totally real subfield $F_0=\Q(\theta)$. We collect here some basic facts about the arithmetic properties of these fields.

\begin{proposition}\label{Farithmetic}
The extension $F_0/\Q$ is cyclic cubic, with
$\OFz=\Z[\theta]$. Moreover,
\[
h(F)=h(F_0)=h^+(F_0)=1,
\qquad
\OFz^{\times,+}=(\OFz^\times)^2,
\]
where $h^+$ denotes the narrow class number and
$\OFz^{\times,+}$ denotes the totally positive units of $F_0$.
\end{proposition}
\begin{proof}
The description of $F_0$ and its ring of integers follows
from standard cyclotomic theory (cf. \cite[Proposition 2.16]{Washington}). The minimal polynomial
of $\theta$ is $X^3+X^2-2X-1$, of discriminant $49$.
Hence the Minkowski bound for $F_0$ is $14/9<2$,
giving $h(F_0)=1$.

The field $F$ has discriminant $-7^5$ and Minkowski bound $\left(4/\pi\right)^3\frac{6!}{6^6}\sqrt{7^5}<5.$
Since $2$ and $3$ have residue degrees $3$ and $6$ in
$F/\Q$, respectively, there are no prime ideals of norm
at most $4$. Thus $h(F)=1$.

Finally, under the real embeddings of $F_0$, the units $-1$, $\theta$, and $\theta^2-2$ have signatures $(-,-,-)$, $(+,-,-)$, and $(-,-,+)$, respectively, which generate $\{\pm1\}^3$. Thus the sign map on the units is surjective, whence $h^+(F_0)=1$ and by Dirichlet's
unit theorem, $\OFz^{\times,+}=(\OFz^\times)^2$.
\end{proof}

We are interested in curves $C_t$ in the family $M[17]$
whose Jacobians have complex multiplication by certain
quadratic CM extensions of $F$. To construct these
CM fields, we use rational auxiliary primes $\ell$ satisfying the following assumption (unless otherwise noted).

\begin{assumption}\label{ass:ell}
We assume that $\ell$ is a rational prime satisfying $\ell\equiv31$ modulo $56$.
\end{assumption}

Define 
\begin{equation}
    E=F(\sqrt{-\ell}),\qquad E_{0}=F_0((\zeta-\zeta^{-1})\sqrt{-\ell}).
\end{equation}
 Then $E$ is a CM field and $E_0$ its maximal totally real subfield. The next lemma records some facts we will need to show uniqueness of principally polarized abelian varieties defined over $\R$ with CM by orders in $E$.

\begin{lemma}\label{lemma1}
Let $\ell$ be as in Assumption~\ref{ass:ell}.
\begin{enumerate}
\item The prime $\ell$ is inert in $F/\Q$.
The extension $E/F$ is ramified
exactly at the prime above $\ell$, while
$E/E_{0}$ is unramified at every finite prime.

\item We have
\[
\left(\frac{2}{\ell}\right)
=\left(\frac{7}{\ell}\right)=1,
\]
and for every odd rational prime $p\ne\ell$,
\[
\left(\frac{-\ell}{p}\right)
=\left(\frac{p}{\ell}\right).
\]
\end{enumerate}

\end{lemma}

\begin{proof}

Since $\ell\equiv31\pmod{56}$, we have
$\ell\equiv3\pmod7$ and $\ell\equiv7\pmod8$.
As $3$ has order $6$ modulo $7$, the prime
$\ell$ is inert in $F/\Q$, and hence $(\ell)$
is prime in $F_0$ and inert in $F/F_0$.
Moreover, $-\ell\equiv1\pmod8$ is a square
in $\Q_2$. In particular, $\ell$ is totally positive,
prime to $7$, generates a prime ideal of
odd norm $\ell^3$, and satisfies
$-\ell\equiv1\pmod{4\OFz}$.
Thus \cite[Assumption~3.1]{LMPT} holds
with $\lambda=\ell$, and hence so does \cite[Lemma 3.3]{LMPT}, giving that the extension $E/F$
is unramified away from $\ell$, and that $E/E_0$ is
unramified at every finite prime. Since $T^2+\ell$ is Eisenstein at the unique prime of $F$ above $\ell$, $E/F$ indeed ramifies there. This proves (1).

Now observe $\ell\equiv7\pmod8$ gives
$\left(\frac{2}{\ell}\right)=1$. Since $\ell\equiv3\pmod7$
and $\ell\equiv3\pmod4$, quadratic
reciprocity gives
\[
\left(\frac7\ell\right)
=-\left(\frac\ell7\right)=1.
\]
For every odd prime $p\ne\ell$, it also gives
\[
\left(\frac{-\ell}{p}\right)
=\left(\frac{-1}{p}\right)
 \left(\frac{\ell}{p}\right)
=\left(\frac p\ell\right),
\]
proving (2).
\end{proof}

Let $\mathrm{Sh}=\mathrm{Sh}(\mu_7,\mathfrak{f})$ denote
the Deligne--Mostow PEL-type moduli stack associated with the family
$M[17]$, as in \cite[\S2.4]{LMPT}. It parametrizes principally polarized abelian sixfolds equipped with a compatible $\OF$-action of signature
$\mathfrak{f}'=(2,2,1,1,0,0)$.
Relabelling the $\OF$-action by $\zeta\mapsto\zeta^2$
as in \cite[\S2.1]{LMPT}, we work instead with the adjusted signature
\begin{equation}\label{signature}
    \mathfrak{f}=(1,2,0,2,0,1).
\end{equation}
Since $\dim(\mathrm{Sh})=\sum_{j=1}^{3}\mathfrak f_j\mathfrak f_{7-j}=1$,
the signature $\mathfrak{f}$ is simple in the sense of
\cite[\S3.4]{LMPT}.

For $1\leq j\leq6$, let $\sigma_j:F\hookrightarrow\C$
be given by $\sigma_j(\zeta)=\zeta^j$, and denote its two
extensions to $E$ by $(\sigma_j,\pm)$, according to the
sign of the imaginary part of the image of $\sqrt{-\ell}$.
A CM type $\Phi$ for $E$ is a subset of $6$ complex embeddings of $E$, no two of which are complex conjugate, and $\Phi$ is said to be compatible with $\mathfrak{f}$ if for every $j$,
\[
\#\{\varphi\in\Phi:\varphi|_F=\sigma_j\}=\mathfrak f_j.
\]
For $\mathfrak{f}$ as in \eqref{signature}, a compatible CM type for $E$ is given by
\begin{equation}\label{eq:CMtype-seven}
\Phi=\{(\sigma_1,+),(\sigma_2,+),(\sigma_2,-),
       (\sigma_4,+),(\sigma_4,-),(\sigma_6,+)\}.
\end{equation}

\begin{proposition}[Special case of {\cite[Theorem~3.12]{LMPT}}]
\label{prop:CM-unique-seven}
Let $\ell\equiv31\pmod{56}$ be prime, and let
$\Phi$ be the CM type in \eqref{eq:CMtype-seven}.
If there exists a principally polarized abelian sixfold
with CM by $\OO_E$ of type $\Phi$, which is fixed under complex conjugation, then it is unique up to isomorphism.
\end{proposition}
\begin{proof}
By Proposition~\ref{Farithmetic}, $h(F)=1$. As we saw in the proof of Lemma~\ref{lemma1}(1), Assumption~\ref{ass:ell} implies that
\cite[Assumption~3.1]{LMPT} is satisfied with $\lambda=\ell$ and that $\ell$ is inert in $F/\Q$, hence in $F/F_0$ as well. Since the signature $\mathfrak{f}$ is simple, \cite[Lemma~3.10]{LMPT} applies and the CM type $\Phi$ is primitive. Thus all the hypotheses of \cite[Theorem~3.12]{LMPT} are met.
\end{proof}

\begin{remark}\label{rem:intermediate-orders}

There are two orders in $E$ containing $\OO_F[\sqrt{-\ell}]$ that are stable under complex conjugation: $\OO_E$ and $\OO_F[\sqrt{-\ell}]$. In Theorem~\ref{prop:two-real-CM-six}, we
show that the uniqueness statement holds
verbatim upon replacing the maximal order $\OO_E$
by the non-maximal order $\OO_F[\sqrt{-\ell}]$.
\end{remark}

\begin{theorem}[Criterion for basic reduction]\label{prop:CM-basic}

Suppose $A$ is an abelian sixfold defined over a number
field $K$ containing $F_0$. Suppose $A$ has complex multiplication
by an order in $E$ and has CM type $\Phi$. If a rational prime $p$ does not split in $\Q(\sqrt{-\ell})/\Q$, then the reduction of $A$ at primes of $K$ above $p$ is basic.
\end{theorem}
\begin{proof}
Since $A$ has CM, after replacing $K$ by a finite extension, we may assume that $A$ has good reduction at every prime above $p$ and that the CM action is defined over $K$. Note that Lemma~\ref{lemma1} implies $p\neq 7$, so by \cite[Example~2.7]{LMPT}, we are reduced to showing that the Newton polygon of the reduction of $A$ is
\[
    \begin{cases}
        \mathrm{ord}^4\oplus\mathrm{ss}^2
            & p\equiv 1\pmod 7,\\
        (1/6,5/6)
            & p\equiv 2,4\pmod 7,\\
        \mathrm{ss}^6
            & p\equiv 3,5,6\pmod 7,
    \end{cases}
\]
where $\mathrm{ord}=\{0,1\}$, $\mathrm{ss}=\{1/2,1/2\}$,
and the slopes $1/6$ and $5/6$ each occur with
multiplicity $6$. 

Recall $F=\Q(\zeta_7)$ and $E=F(\sqrt{-\ell})$, so that
$[F:\Q]=6$ and $[E:\Q]=12$. Since $A$ has dimension $6$
and CM by $E$, the decomposition $E\otimes_{\Q}\Q_p=\prod_{v\mid p}E_v$ induces, up to isogeny, a decomposition of the attached $p$-divisible group $A[p^\infty]\sim\bigoplus_{v\mid p}G_v$, where each $G_v$ is a CM $p$-divisible group of height
$h_v=[E_v:\Q_p]$ and dimension $d_v$ equal to the number
of elements of $\Phi$ inducing the place $v$. By the Shimura--Taniyama formula \cite[\S5]{tate}, the reduction of $G_v$ is isoclinic of slope $d_v/h_v$, with multiplicity $h_v$. Now we use this to compute the three cases.

\begin{enumerate}[leftmargin=*]
    \item Suppose $p\equiv 1\pmod 7$. Then $p$ splits completely
in $F/\Q$, and each prime of $F$ above $p$ is inert
in $E/F$. Thus $A[p^\infty]$ decomposes into six factors, each of height $2$, with dimensions
$1,2,0,2,0,1$, respectively, by \eqref{signature}. Hence the Newton polygon is
$\mathrm{ord}^4\oplus\mathrm{ss}^2$.

\item Suppose $p\equiv2,4\pmod7$. Then there are two primes of $F$ above $p$, each of degree $3$ and hence inert in $E/F$
since $p$ is inert in $\Q(\sqrt{-\ell})/\Q$ by assumption. Thus
$A[p^\infty]$ decomposes into two factors each of height $6$.
Identifying $\Gal(F/\Q)\simeq(\Z/7\Z)^\times$,
the decomposition group of either prime is
$\langle p\rangle=\{1,2,4\}$. Thus $\sigma_1,\sigma_2,\sigma_4$
induce one prime and $\sigma_3,\sigma_5,\sigma_6$ the other, so the two factors have dimensions $\mathfrak f_1+\mathfrak f_2+\mathfrak f_4=5$ and $\mathfrak f_3+\mathfrak f_5+\mathfrak f_6=1$,
respectively, by inertness in $E/F$ and \eqref{signature}. Hence the Newton polygon is $(1/6,5/6)$.

\item Lastly, suppose $p\equiv3,5,6\pmod7$. Suppose first that $p=\ell$. Then by Lemma~\ref{lemma1},
$\ell$ is inert in $F/\Q$ and the unique prime of $F$
above $\ell$ ramifies in $E/F$, so there is a unique
prime $v$ of $E$ above $p$. The corresponding CM
$p$-divisible group has height $12$ and dimension $6$,
and hence the Newton polygon is $\mathrm{ss}^6$.

Now suppose $p\neq\ell$. Let $\mathfrak p$ be a prime of
$F_0$ above $p$. Then $\mathfrak p$ is inert in $F/F_0$
since $-1\in\langle p\rangle$, and in
$F_0(\sqrt{-\ell})/F_0$ since its residue degree is odd
and $p$ is inert in $\Q(\sqrt{-\ell})/\Q$.
As $E/F_0$ is biquadratic, $\mathfrak p$ splits in the
remaining quadratic subfield $E_0$, and both primes above
$\mathfrak p$ are inert in $E/E_0$ also. Thus every prime of
$E$ above $p$ is stable under complex conjugation. Hence
the corresponding factors of $A[p^\infty]$ are self-dual
up to isogeny, and their reductions are isoclinic of slope
$1/2$. Therefore the Newton polygon is $\mathrm{ss}^6$. \qedhere
\end{enumerate}
\end{proof}

\section{Existence of real CM points}\label{sec:triangle}

Let $S$ denote the coarse moduli space of $\mathrm{Sh}$.
The goal of this section is to establish the existence of
CM points in $S(\R)$ satisfying the conditions of our
uniqueness theorem from the preceding section. Following \cite[\S\S2,4]{LMPT}, we make use of three
different descriptions of $S$: algebraic, as the
projective line with coordinate given by the Klein
$J$-function; arithmetic, as a unitary Shimura curve
associated to an integral PEL datum; and analytic,
as the quotient of $\H$ by the triangle group
$\Delta=\Delta(2,3,14)$.

The first half of this section is devoted to explicit
computations. We describe the unitary similitude group
associated to $S$ and compute generators of the corresponding
Fuchsian group $\Delta$. The trace-zero stabilizers of
the vertices of a fundamental hyperbolic triangle for
$\Delta$ give rise to quadratic forms whose representations
of suitable primes yield real CM points by
\cite[Proposition~4.20]{LMPT}.

In the second half, we study representability by the above
quadratic forms using the theory developed in \cite{zemkova}.
By expressing the quadratic forms in terms of relative
norms from a certain quadratic extension of $F_0$, we
show that every prime $\ell$ satisfying our Assumption \ref{ass:ell}
is represented. In fact, by studying the action of a
norm-one unit on the solutions of the norm equation, we
also establish the existence and uniqueness of a real
CM point with endomorphism ring the non-maximal order $\OF[\sqrt{-\ell}]$.

Let us fix some notation which we will make frequent reference to throughout this section.

\begin{notation}
Recall the embeddings $\sigma_i$ from \eqref{eq:CMtype-seven} and write $\tau_j=\sigma_j|_{F_0}$ for $j=1,2,3$. Put
\[
 \epsilon=\zeta^2+\zeta^{-2},\quad
 \alpha=\zeta^2-\zeta^{-2},\quad
 u=\epsilon^{-2}-1=\theta^2+2\theta,\quad
 \pi_7=-\alpha^2,\quad d=u-1.
\]

\end{notation}
Using $\theta^3+\theta^2-2\theta-1=0$, one checks that the following identities of relevance to us hold:
\[
 \epsilon^{-1}=-(1+\theta),\qquad
 u^{-1}=\theta-1,\qquad
 \pi_7=u-u^{-1}.
\]
In particular, $\epsilon,u\in\OFz^\times$,
$u\pi_7=\epsilon^{-2}d$, and $(d)=(\pi_7)$ is the
unique prime of $F_0$ above $7$.

\subsection{Explicit computations on the Shimura curve}\label{computations}

By \cite[Lemma~2.4]{LMPT}, we identify $S$ with the
projective line via the Klein $J$-function. Let $P,Q,R$
denote the points with $J$-coordinates $\infty,0,27/4$,
respectively. We will identify these points as the images
of the vertices of our fundamental triangle under the
complex uniformization of $S$.

To compute generators of $\Delta$, we would like to make
use of the general complex uniformization results in
\cite[\S4]{LMPT}. In particular, let $V=F^2$ and $\Lambda=\OF^2$. If the signature conditions of
\cite[Notation~4.4]{LMPT} are met, then the uniformizing group can be described explicitly as $\Delta=(\mathrm{GU}_2(\OFz)/Z)
    \cap\mathrm{PSL}_2(\R)$. Here $Z$ is the center of $\GL_2(\C)$, $\mathrm{GU}_2=\mathrm{GU}(V,(\cdot,\cdot))$ is the unitary similitude group associated to the integral PEL datum of $M[17]$ (i.e. the subgroup of $\mathrm{GL}(V)$ preserving the Hermitian form up to a scalar), and the intersection is taken in isotropic coordinates. We check that this applies to $M[17]$ below.

In the notation of
\cite[Proposition~6.14]{data}, the integral PEL datum
of $M[17]$ is given by the alternating form
\[
 \langle x,y\rangle=\Tr_{F/\Q}(x^t B\overline y),
 \qquad
 B=\frac{\xi_1}{1+\zeta^3+\zeta^4}
 \begin{bmatrix}
    \epsilon&-\zeta^2\\
    -\zeta^5&\epsilon
 \end{bmatrix},
\]
where $\xi_1=(\zeta-\zeta^{-1})/7$. We make an integral change of basis and rescale the
associated Hermitian form by a unit of $F_0$ to put it
in the diagonal form of \cite[Notation~4.2]{LMPT},
without changing the underlying integral PEL datum. Let $\beta_0=7/(\zeta^4-\zeta^3)$ as in
\cite[Example~4.3]{LMPT}. Since
$\beta_0\xi_1=\zeta^3+\zeta^4=\epsilon u$,
a direct computation gives
\[
 U^t(\beta_0 B)\overline U=\diag(u,-1),
 \qquad
 U=\begin{bmatrix}
    \zeta^5/\epsilon&1\\
    1&0
 \end{bmatrix}\in\GL_2(\OF).
\]
Replacing $\beta_0$ by $\beta=(\theta-1)\beta_0$ (which is permissible since $\theta-1\in\OFz^\times$ and $\tau_1(\theta-1)>0$),
we obtain the Hermitian form
\begin{equation}\label{hermitian}
    (x,y)=x^t A\overline y,\qquad
 A=(\theta-1)\diag(u,-1)=\diag(1,1-\theta)=:\diag(v_1,v_2),
\end{equation}
so that $\langle x,y\rangle=
\Tr_{F/\Q}(\beta^{-1}(x,y))$ in the new basis. Since $\tau_j(\theta)=2\cos(2\pi j/7)$, we have
$\tau_1(v_1)>0$, $\tau_1(v_1v_2)<0$, and
$\tau_j(v_1v_2)>0$ for $j=2,3$. Thus the conditions of \cite[Notation~4.4]{LMPT} are
satisfied, whence by \cite[Proposition~4.10]{LMPT} we
have the desired complex uniformization with $\Delta$ as above,
\[
    \pi:\H\longrightarrow S(\C)\simeq\Delta\backslash\H.
\]
Henceforth, we identify $F$ with its image in $\C$ under
$\sigma_1$ and $F_0$ with its image in $\R$ under
$\tau_1$.
\medskip

We now determine three matrices in $\GL_2(F)$ generating
the triangle group $\Delta=\Delta(2,3,14)$.
\begin{defi}
In standard coordinates, let
\[
 A_P=\begin{bmatrix}-\zeta^{-2}&0\\0&\zeta^2\end{bmatrix},\qquad
 A_Q=\begin{bmatrix}-\zeta^2/\epsilon&1\\u&-\zeta^{-2}/\epsilon\end{bmatrix},
 \qquad
 A_R=\begin{bmatrix}1/\epsilon&-\zeta^{-2}\\
              \zeta^2u&-1/\epsilon\end{bmatrix}.
\]
\end{defi}

\begin{proposition}\label{prop:triangle-seven}
The matrices $A_P,A_Q,A_R$ belong to $\mathrm{GU}_2(\OFz)$,
have orders $14,3,2$, respectively, and satisfy $A_PA_QA_R=I$.
\end{proposition}
\begin{proof}
A direct computation shows that each matrix preserves $A$.
A direct computation shows that each matrix preserves $A$.
Since $\zeta$ is a primitive seventh root of unity, $A_P$
clearly has order $14$. As in \cite[Proposition~5.4]{LMPT},
we found the remaining matrices by fixing $A_P$ and imposing
the conditions $\Tr(A_Q)=-1$, $\det(A_Q)=1$ and
$\Tr(A_PA_Q)=0$, which, by Cayley--Hamilton, ensure that
$A_Q$ and $A_R=A_PA_Q$ have orders $3$ and $2$, respectively.
\end{proof}

\begin{proposition}\label{vertices}
The images of the fixed points $\widetilde P,\widetilde Q,\widetilde R$
of $A_P,A_Q,A_R$ in $\H$ under $\pi$ are $P,Q,R$, respectively.
A fundamental domain for the action of $\Delta$ is the union of two
adjacent copies of the hyperbolic triangle with these vertices.
\end{proposition}
\begin{proof}
Let $\Delta'\subseteq\Delta$ be the subgroup generated by
the projective images of $A_P,A_Q,A_R$. By
Proposition~\ref{prop:triangle-seven}, these have orders
$14,3,2$, respectively. A direct computation shows that
the corresponding rotations have angles, up to sign,
$\pi/7,2\pi/3,\pi$, respectively. Since $A_PA_QA_R=I$,
the hyperbolic triangle with vertices $\widetilde P,\widetilde Q,
\widetilde R$ has angles $\pi/14,\pi/3,\pi/2$.

By \cite[\S2.2]{LMPT}, the stabilizers at $P,Q,R$ have
orders at least $14,3,2$, respectively. Thus, as in
\cite[Remark~5.10]{LMPT}, comparison of hyperbolic areas
gives
\[
 \operatorname{Area}(\Delta\backslash\H)
 \geq 2\pi\left(1-\frac1{14}-\frac13-\frac12\right)
 =\operatorname{Area}(\Delta'\backslash\H).
\]
Hence $\Delta'=\Delta$, and the stabilizer orders identify
the images of the vertices.
\end{proof}

\begin{lemma}\label{lem:gamma-seven}
In standard coordinates, the trace-zero stabilizers of
$\widetilde P,\widetilde Q,\widetilde R$ may be taken to be
\[
 \gamma_P=\begin{bmatrix}-\alpha&0\\0&\alpha\end{bmatrix},\quad
 \gamma_Q=\begin{bmatrix}-\alpha/\epsilon&2\\2u&\alpha/\epsilon\end{bmatrix},
 \quad
 \gamma_R=\begin{bmatrix}\alpha/\epsilon&-\zeta^{-2}\alpha\\
 \zeta^2\alpha u&-\alpha/\epsilon\end{bmatrix}.
\]
Their determinants are $\pi_7,3,\pi_7$, respectively.
\end{lemma}
\begin{proof}
As in \cite[Lemma~5.11]{LMPT}, take
$\gamma_P=(\alpha/\epsilon)(2A_P-\alpha I)$,
$\gamma_Q=2A_Q+I$ and $\gamma_R=\alpha A_R$.
\end{proof}

Having computed all the requisite ingredients, we can now compute the relevant quadratic forms we will work with in the next subsection.
\begin{corollary}\label{cor:qforms-seven}
The three quadratic forms $q_{i,j}(x,y)=\det(x\gamma_i+y\gamma_j)$
for $M[17]$ are:

\begin{enumerate}
    \item $ q_{Q,R}(x,y)=3x^2-2\pi_7xy+\pi_7y^2$, with discriminant $\Delta_{Q,R}=4d$.
    \item $q_{Q,P}(x,y)=3x^2+2\pi_7\epsilon^{-1}xy+\pi_7y^2$, with discriminant $\Delta_{Q,P}=16u\pi_7$.
    \item $q_{P,R}(x,y)=\pi_7(x^2-2\epsilon^{-1}xy+y^2)$, with discriminant $\Delta_{P,R}=4u\pi_7^2.$
\end{enumerate}

\end{corollary}
\begin{proof}
This follows from direct computation. For example, by Lemma~\ref{lem:gamma-seven}, we have
\[
 x\gamma_Q+y\gamma_P=
 \begin{bmatrix}
 -\alpha(\epsilon^{-1}x+y)&2x\\
 2ux&\alpha(\epsilon^{-1}x+y)
 \end{bmatrix}.
\]
Taking determinants gives
\[
 q_{Q,P}(x,y)=\pi_7(\epsilon^{-1}x+y)^2-4ux^2
 =3x^2+2\pi_7\epsilon^{-1}xy+\pi_7y^2,
\]
since $\pi_7\epsilon^{-2}-4u=3$. Thus $\Delta_{Q,P}=4\pi_7^2\epsilon^{-2}-12\pi_7
 =4\pi_7(\pi_7\epsilon^{-2}-3)=16u\pi_7.$
The other two cases follow similarly, using
$d=\pi_7(\pi_7-3)$ and $\epsilon^{-2}=u+1$ for (1) and (3), respectively.
\end{proof}

Note that $q_{P,R}$ is not primitive, since all its
coefficients are divisible by $\pi_7$. The quadratic forms $q_{Q,R}$ and $q_{Q,P}$ however are primitive
and give rise to the same quadratic extension
$F_0(\sqrt{\Delta_{Q,R}})
 =F_0(\sqrt{\Delta_{Q,P}})
 =F_0(\sqrt d)$ since $u\pi_7=\epsilon^{-2}d$.
The former is fundamental in the sense of
\cite[Definition~2.1]{zemkova}, whereas the latter is
not fundamental because of the power of $2$ dividing
$\Delta_{Q,P}$. We change variables to write $q_{Q,P}$
in a simpler form, which we work with.

\begin{lemma}\label{lem:q-integrality-seven}
Suppose $x,y\in F_0$. Write $X=2x$, $Y=2y$ and $Z=y+\epsilon^{-1}x$.
\begin{enumerate}
\item The matrix $x\gamma_Q+y\gamma_P$ has entries in $\OF$ if and
only if $X,Y\in\OFz$ and $Y\equiv-\epsilon^{-1}X\pmod{2\OFz}$,
which is equivalent to $X,Z\in\OFz$.
\item With respect to this change of variables,
\[
 q_{Q,P}(x,y)=-u\left(X^2-\frac{\pi_7}{u}Z^2\right).
\]
\item For $X,Z\in\OFz$, $q_{Q,P}(x,y)\equiv-1\pmod{4\OFz}$
if and only if either
\begin{equation}\label{eq:dyadic-classes-seven}
 \textup{(a) } (X,Z)\equiv(0,\epsilon^{-1})\quad\text{or}\quad
 \textup{(b) } (X,Z)\equiv(\epsilon,1)\pmod{2\OFz}.
\end{equation}
\item The entries of $I+x\gamma_Q+y\gamma_P$ are all zero modulo
$2\OF$ in case \textup{(a)} and are not all zero modulo
$2\OF$ in case \textup{(b)}.
\end{enumerate}
\end{lemma}
\begin{proof}
We follow \cite[Lemma~5.14]{LMPT}.
\begin{enumerate}
\item By Lemma~\ref{lem:gamma-seven}, the coefficients of
$x\gamma_Q+y\gamma_P$ are
$\pm\alpha(\epsilon^{-1}x+y)$, $2x$, and $2xu$.
Since $(\alpha)$ is the ramified prime above $7$ and
$Z\in F_0$, the valuation of $Z$ at $(\alpha)$ is even.
Thus the integrality condition is equivalent to
$2x\in\OFz$ and $\epsilon^{-1}x+y\in\OFz$.

\item We compute that
\[q_{Q,P}(x,y)
 =\det\begin{bmatrix}
 -\alpha Z&X\\uX&\alpha Z
 \end{bmatrix}
 =\pi_7Z^2-uX^2
 =-u\left(X^2-\frac{\pi_7}{u}Z^2\right).\]

\item Note that
$\Omega=\{i+j\theta+k\theta^2:i,j,k\in\{0,1\}\}$
is a set of representatives for the cosets of $\OFz$
modulo $2\OFz$. By part (2), the congruence of
$q_{Q,P}(x,y)$ modulo $4\OFz$ is determined by the
congruences of $X$ and $Z$ modulo $2\OFz$.
We check the $64$ pairs $(X,Z)$ with $X,Z\in\Omega$
to determine if $q_{Q,P}(x,y)\equiv-1\pmod{4\OFz}$,
leading to the two listed pairs.

\item Note that $\alpha\equiv\epsilon\pmod{2\OF}$.
So the entries of $I+x\gamma_Q+y\gamma_P$ are
$1\pm\epsilon Z$, $X$, and $uX$ modulo $2\OF$.
It suffices to check the case $(X,Z)=(0,\epsilon^{-1})$
in case \textup{(a)}, and the case $(X,Z)=(\epsilon,1)$
in case \textup{(b)}.
\qedhere
\end{enumerate}
\end{proof}
\subsection{Representability by quadratic forms}\label{sec:existence}

For distinct $i,j\in\{P,Q,R\}$, let $G_{i,j}$ denote
the hyperbolic geodesic through $\widetilde i$ and
$\widetilde j$. As in \cite[Definition~4.19]{LMPT},
we say that $q_{i,j}$ represents $\ell$ if
$q_{i,j}(x,y)=\ell$ for some $x,y\in F_0$ such that
$x\gamma_i+y\gamma_j\in M_2(\OF)$. By
\cite[Lemma~4.16 and Proposition~4.20]{LMPT},
the fixed point of this matrix lies on $G_{i,j}$
and maps under $\pi$ to a real CM point.

We now show that $q_{Q,P}$ represents every one of
our auxiliary primes $\ell\equiv31\pmod{56}$ by
expressing it, up to a unit of $\OFz$, as a relative
norm from $F_0(\sqrt d)$ to $F_0$. In fact, by considering
the action of a unit of norm one on these
representations, we obtain two distinct real CM
points, one with endomorphism ring $\OO_E$ and
the other with endomorphism ring $\OF[\sqrt{-\ell}]$.

    \begin{lemma}\label{lem:L-arithmetic}
Let $L=F_0(\sqrt d)$ and put $\eta=u+(1+\theta)\sqrt d.$
Then the following hold:
\begin{enumerate}
\item $\OO_L=\OFz[\sqrt d]$ and $L$ has class number one.
\item $\OO_L^\times=\OFz^\times\langle\eta\rangle$.
\item $\Nm_{L/F_0}(\eta)=1$ and
$\Nm_{L/F_0}(\OO_L^\times)=\OFz^{\times,+}$.
\end{enumerate}
\end{lemma}

\begin{proof}
First observe that since $\theta=d^2-d-5\in\Q(\sqrt d)$, we have $L=F_0(\sqrt d)=\Q(\sqrt d)$. Then writing $s=\sqrt d$, SageMath gives that $s$ has minimal polynomial $T^6-7T^2-7$,
that $\OO_L=\Z[s]=\OFz[s]$, that $L$ has class number
one, and that a system of fundamental units is 
\[
 s^4-s^2-5,\qquad s^4-2s^2-5,\qquad
 s^5-s^3+s^2-4s+1.
\]
The first two units belong to $F_0$, while the third is
\[
 (s^2+1)+(s^4-s^2-4)s=u+(1+\theta)\sqrt d=\eta.
\]
Moreover, since $(1+\theta)^2=u+1$ and $d=u-1$, we have
\[
 \Nm_{L/F_0}(\eta)=u^2-(1+\theta)^2d=1.
\]
Thus every unit of $L$ is of the form $c\eta^n$ with
$c\in\OFz^\times$ and $n\in\Z$, and its relative norm
is $c^2$. Conversely, every such square is the norm of
$c$ itself. By Proposition~\ref{Farithmetic}, these
squares are precisely the totally positive units of $F_0$.
\end{proof}

\begin{proposition}\label{prop:normforms}
Put $r=\sqrt{\pi_7/u}$. With our variables $X=2x$ and
$Z=y+\epsilon^{-1}x$ from
Lemma~\ref{lem:q-integrality-seven}, we have
\[
 q_{Q,P}(x,y)=-u\Nm_{L/F_0}(X+rZ).
\]
\end{proposition}

\begin{proof}
Since $L/F_0$ is quadratic and
$r=\sqrt{\pi_7/u}=\sqrt{\epsilon^{-2}d/u^2}=(1+\theta)\sqrt d/u\in L$
we have
\[
 \Nm_{L/F_0}(X+rZ)
 =(X+rZ)(X-rZ)
 =X^2-\frac{\pi_7}{u}Z^2,
\]
which we recognize from
Lemma~\ref{lem:q-integrality-seven}(2).
\end{proof}

As in \cite[Definition~4.19]{LMPT}, we say that $q_{i,j}$
represents $\ell$ if $q_{i,j}(x,y)=\ell$ for some $x,y\in F_0$
such that $x\gamma_i+y\gamma_j\in M_2(\OF)$.

\begin{proposition}\label{cor:rational-ell-splitting}
The quadratic form $q_{Q,P}$ represents every auxiliary prime
$\ell\equiv31\pmod{56}$.
\end{proposition}

\begin{proof}
By Proposition~\ref{prop:normforms} and
Lemma~\ref{lem:q-integrality-seven}(1), it suffices to
find $X,Z\in\OFz$ satisfying
\begin{equation}\label{eq:normform}
 \Nm_{L/F_0}(X+rZ)=-\frac{\ell}{u}.
\end{equation}
Since $r$ is a unit multiple of $\sqrt d$, we have
$\OO_L=\OFz[r]$ by Lemma~\ref{lem:L-arithmetic}(1).
Thus \eqref{eq:normform} amounts to finding an element
of $\OO_L$ of relative norm $-\ell/u$. To do this, note that $\ell$ is inert in $F_0/\Q$ by
Lemma~\ref{lemma1}, so $\OFz/(\ell)\simeq\F_{\ell^3}$
and we have
\[
 \left(\frac d{(\ell)}\right)_{F_0}
 =\leg{\Nm_{F_0/\Q}(d)}{\ell}
 =\leg7\ell=-\leg\ell7=1
\]
by quadratic reciprocity. Thus $(\ell)$ splits in
$L/F_0$, and either prime $\mathfrak L$ above $(\ell)$
satisfies
\[
 \Nm_{L/F_0}(\mathfrak L)=(\ell)=(-\ell/u).
\]
By Lemma~\ref{lem:L-arithmetic}(1), $L$ has class
number one, so we may write $\mathfrak L=(z)$ with
$z=a+rb$ for some $a,b\in\OFz$. Taking relative norms
gives
\begin{equation}\label{normequality}
    \Nm_{L/F_0}(z)=a^2-r^2b^2=v\ell
\end{equation}
for some $v\in\OFz^\times$. Dividing by the unit $-uv$
would give us the desired norm, so it remains to show
that $-uv$ is itself the norm of a unit $e\in \OO_L^\times$,
for then we get exactly
\[
 \Nm_{L/F_0}\left(\frac ze\right)
 =\frac{v\ell}{-uv}=-\frac{\ell}{u}.
\]
By Lemma~\ref{lem:L-arithmetic}(3), $-uv$ being a norm is equivalent to its total positivity. Recall from the verification of the signature conditions
in Section~\ref{computations} it follows that $u$
has signs $(+,-,-)$. Also recall $\pi_7$ is totally positive and $r^2=\pi_7/u$, hence we have $\tau_j(r^2)<0$ for $j=2,3$.
Thus \eqref{normequality} implies that
$\tau_j(v)>0$ for $j=2,3$.
To determine the remaining sign, we reduce modulo
$(r^2)=(\pi_7)$ to obtain $v\ell\equiv a^2\pmod{(\pi_7)}.$
Since $\ell\equiv3\pmod7$ is a nonsquare in
$\OFz/(\pi_7)\simeq\F_7$, so is $v$, but by
Proposition~\ref{Farithmetic}, every totally positive
unit of $F_0$ is a square, so $v$ cannot be totally
positive. Thus $\tau_1(v)<0$, and $-uv$ is totally
positive, as required.
\end{proof}

Now using the action of the norm-one unit
$\eta$ on such $X$ and $Z$ from the preceding result, we obtain, for each $\ell$, a second representation corresponding to a real
CM point with CM by the non-maximal order. The following lemma will be used to show its existence.

\begin{lemma}\label{lem:switching-six}
Multiplication by $\eta$ induces the linear transformation
\[
 T\colon F_0^2\longrightarrow F_0^2,\qquad
 (X,Z)\longmapsto(uX+\pi_7Z,uX+uZ).
\]
The transformation $T$ takes integral solutions of
\eqref{eq:normform} to integral solutions and interchanges
the two congruence classes in \eqref{eq:dyadic-classes-seven}.
\end{lemma}

\begin{proof}
Since $r=(1+\theta)\sqrt d/u$,
$\eta=u+(1+\theta)\sqrt d=u(1+r)$. Using $ur^2=\pi_7$, compute
\[
 \eta(X+rZ)=u(1+r)(X+rZ)
 =(uX+\pi_7Z)+(uX+uZ)r,
\]
giving the first claim. Then write $(X',Z')=T(X,Z)$, so we have $X',Z'\in\OFz$
whenever $X,Z\in\OFz$. Moreover,
$\Nm_{L/F_0}(\eta)=1$ by Lemma~\ref{lem:L-arithmetic}(3),
so we get
\[
 \Nm_{L/F_0}(X'+rZ')
 =\Nm_{L/F_0}(\eta)\Nm_{L/F_0}(X+rZ)
 =\Nm_{L/F_0}(X+rZ),
\]
showing the second claim. Finally, reducing modulo $2\OFz$, we obtain
\[
 T(0,\epsilon^{-1})\equiv(\epsilon,1),\qquad
 T(\epsilon,1)\equiv(0,\epsilon^{-1}),
\]
completing the proof.
\end{proof}

We will also deduce uniqueness for this non-maximal CM point from uniqueness for the maximal order. To this end, we will need to show that the algebraic action of $\eta$ on representations of $\ell$ (i.e. $G_{QP}$) descends to an involution on the corresponding CM points of $S(\R)$.

\begin{notation}
For $x,y\in\R$, take $X=2x$ and $Z=y+\epsilon^{-1}x$ as in Lemma \ref{lem:q-integrality-seven}, and put
\[
 M(X,Z)
 :=x\gamma_Q+y\gamma_P
 =\frac X2\gamma_Q+
 \left(Z-\frac{X}{2\epsilon}\right)\gamma_P
 =\begin{bmatrix}
 -\alpha Z&X\\
 uX&\alpha Z
 \end{bmatrix}.
\]
As in \cite[Proposition~5.16]{LMPT}, we parametrize $G_{Q,P}$
by assigning to the fixed point of $M(X,Z)$ the coordinate
$t=\frac XZ$. By \cite[Lemma~4.16]{LMPT}, the range of $t$ is
determined by
\[
 \det M(X,Z)=\pi_7Z^2-uX^2>0
 \quad\Longleftrightarrow\quad
 t^2<\frac{\pi_7}{u},
\]
so we can identify $G_{Q,P}$ with the interval $(-r,r)$,  where recall $r=\sqrt{\pi_7/u}$. Write $\widehat{PQR}$
for the closed arch in $S(\R)\simeq\mathbb P^1(\R)$
from $P$ to $R$ containing $Q$. 
\end{notation}

\begin{lemma}\label{lem:arch-segment-seven}
The uniformization map $\pi$ gives a homeomorphism
between $[0,r^2]$ and $\widehat{PQR}$.
\end{lemma}

\begin{proof}
We follow \cite[Lemmas~6.2 and~6.4]{LMPT}. Observe since $\gamma_P=M(0,1)$ and $\gamma_Q=M(2,\epsilon^{-1})$,
by Lemma~\ref{lem:q-integrality-seven}, the parameters
of $\widetilde P$ and $\widetilde Q$ are $0$ and
$2\epsilon<0$, respectively. Since $A_P$ is a rotation of order $14$ about
$\widetilde P$, its seventh power is the half-turn
about $\widetilde P$. In particular, it preserves
$G_{Q,P}$. Moreover, a direct computation gives $ A_P^7M(X,Z)A_P^{-7}=M(-X,Z),$
so that $A_P^7$ acts on the parameter $t$ by
$t\mapsto -t$. Thus $A_P^7\widetilde Q$ has parameter $-2\epsilon>0$.
Since $\widetilde P\widetilde Q$ is an edge of the
fundamental triangle, its image under $A_P^7$ is also
an edge, so $A_P^7\widetilde Q$ is actually the closest
vertex to the right (increasing $t$-coordinate direction) of $\widetilde P$ on $G_{Q,P}$.

We next determine the vertex immediately to the right
of $A_P^7\widetilde Q$. Since $A_Q$ fixes $\widetilde Q$,
we have $A_P^7A_Q^{-1}\widetilde Q=A_P^7\widetilde Q.$ Furthermore, since $\gamma_R$ fixes $\widetilde R$,
the matrix $A_P^7A_Q^{-1}\gamma_R A_QA_P^{-7}$
fixes $A_P^7A_Q^{-1}\widetilde R$.
We can then calculate that $ A_P^7A_Q^{-1}\gamma_R A_QA_P^{-7}=M(\pi_7,u).$
It follows that $A_P^7A_Q^{-1}\widetilde R$ lies on
$G_{Q,P}$ with parameter $\pi_7/u=r^2$. Since $r^2+2\epsilon=d-3>0$, the point $A_P^7A_Q^{-1}\widetilde R$ lies to the right
of $A_P^7\widetilde Q$ and $A_P^7A_Q^{-1}$ takes
the edge $\widetilde Q\widetilde R$ to the edge joining
$A_P^7\widetilde Q$ and $A_P^7A_Q^{-1}\widetilde R$.
Hence these vertices are adjacent.

We have therefore determined three successive vertices
on $G_{Q,P}$, with parameters
\[
 \aunderbrace{0}_{\widetilde P}
 <
 \aunderbrace{-2\epsilon}_{A_P^7\widetilde Q}
 <
 \aunderbrace{r^2}_{A_P^7A_Q^{-1}\widetilde R}.
\]
As $A_P^7,A_P^7A_Q^{-1}\in\Delta$, their images
under $\pi$ are $P,Q,R$, respectively.
By Proposition~\ref{vertices}, the two successive edges
map homeomorphically onto the subarches from $P$ to $Q$
and from $Q$ to $R$, respectively. Their union therefore
maps homeomorphically onto $\widehat{PQR}$, as desired.
\end{proof}

\begin{lemma}\label{lem:switch-halfarches-six}
Under the identification of $\widehat{PQR}$ with $[0,r^2]$
of Lemma~\ref{lem:arch-segment-seven}, multiplication by
$\eta$ induces the decreasing involution
\[
 t\longmapsto\frac{r^2-t}{1-t}.
\]
\end{lemma}

\begin{proof}
In our $t$-coordinate, the map $T$ of
Lemma~\ref{lem:switching-six} is given by
\[
 T(t)=\frac{ut+\pi_7}{ut+u}=\frac{t+r^2}{1+t}.
\]
However, we cannot simply take this as the desired
action on $\widehat{PQR}$, since $T$ maps our interval
$[0,r^2]$ onto $[r^2,2r^2/(1+r^2)]$; to remedy this, compose $T$ with the half-turn about the point of
$G_{Q,P}$ with parameter $r^2$, that is,
$A_P^7A_Q^{-1}\widetilde R$, which returns us
to our original segment. Since $A_R$ is the half-turn
about $\widetilde R$, the half-turn about this point
is given by
\[
 C=A_P^7A_Q^{-1}A_RA_QA_P^{-7}=\begin{bmatrix}
 -u&-\alpha\\
 -u\alpha&u
 \end{bmatrix}=C^{-1}\in\Delta,
\]
and since $C\in\Delta$, $T$ and $CT$ indeed induce the same map on the real arch. Thus it remains to compute, for $z\in G_{Q,P}$ having parameter $t=X/Z$, the $t$-coordinate of $Cz$. Observe the matrix $CM(X,Z)C^{-1}$ fixes $Cz$, since $M(X,Z)$ fixes $z$. We can then calculate this explicitly,
\[
 CM(X,Z)C^{-1}
 =uM\bigl(2\pi_7Z-(u+\pi_7)X,\,
 (u+\pi_7)Z-2uX\bigr).
\]
Hence we can read off the $t$-coordinate of $Cz$ (recalling $r^2=\pi_7/u$) as
\[
 C(t)=\frac{2\pi_7Z-(u+\pi_7)X}{(u+\pi_7)Z-2uX}
 =\frac{2r^2-(1+r^2)t}{1+r^2-2t},
\]
consequently,
\[
 CT(t)=\frac{2r^2-(1+r^2)T(t)}{1+r^2-2T(t)}
 =\frac{r^2-t}{1-t}.
\]
Because $0<r^2=1-u^{-2}<1$, this map is decreasing
and interchanges the endpoints of $[0,r^2]$, and we can directly verify that it is an involution.
\end{proof}

\begin{theorem}[Existence theorem]\label{prop:two-real-CM-six}
Let $\ell\equiv31\pmod{56}$ be prime. There are exactly two
points of $S(\R)$ with CM by $\OF[\sqrt{-\ell}]$, one with endomorphism
ring $\OO_E$ and the other with endomorphism ring $\OF[\sqrt{-\ell}]$.
Both lie on $\widehat{PQR}$ and are interchanged by
multiplication by $\eta$.
\end{theorem}

\begin{proof}
We follow \cite[Corollary~6.14 and Proposition~6.16]{LMPT}. Let $z$ be the point of $\H$ fixed
by $M(X,Z)$, where $(X,Z)$ is a solution of
\eqref{eq:normform}. By Proposition~\ref{cor:rational-ell-splitting}, $q_{Q,P}$
represents $\ell$, and by Lemma~\ref{lem:q-integrality-seven},
the hypotheses $q_{Q,P}(x,y)=\ell$ and
$\ell\equiv-1\pmod4$ imply that $(X,Z)$ satisfies
either case \textup{(a)} or case \textup{(b)} of
\eqref{eq:dyadic-classes-seven}.

Let $(X',Z')=T(X,Z)$ and let $z'$ be the point of
$\H$ fixed by $M(X',Z')$. By
Lemma~\ref{lem:switching-six}, $(X',Z')$ is also a
solution of \eqref{eq:normform}, and $(X,Z)$ satisfies
case \textup{(a)} exactly when $(X',Z')$ satisfies
case \textup{(b)}.

By \cite[Proposition~4.20]{LMPT}, $\pi(z)$ has CM by
$\OO_E$ when $(I+M(X,Z))/2\in M_2(\OF)$; otherwise
it has CM by $\OF[\sqrt{-\ell}]$. By
Lemma~\ref{lem:q-integrality-seven}(4), the former
happens in case \textup{(a)} and the latter in case
\textup{(b)}. Thus, by \cite[Lemma~3.10]{LMPT} and
Remark~\ref{rem:intermediate-orders}, exactly one of
$\pi(z)$ and $\pi(z')$ has endomorphism ring $\OO_E$
and the other has endomorphism ring $\OF[\sqrt{-\ell}]$.

As in \cite[Remark~5.13]{LMPT}, $q_{P,R}$ cannot
represent $\ell$, since integrality of
$x\gamma_P+y\gamma_R$ forces $x,y$ to be integral
at $(\pi_7)$, so that $\pi_7\mid q_{P,R}(x,y)$, a contradiction.
Hence by the argument of \cite[Remark~4.21 and
Lemma~6.2]{LMPT}, every point of $S(\R)$ with CM by
$\OF[\sqrt{-\ell}]$ lies on $\widehat{PQR}$ and
admits a lift on $G_{Q,P}$ giving a solution of
\eqref{eq:normform}.

By Proposition~\ref{prop:CM-unique-seven}, there is
at most one such point with endomorphism ring $\OO_E$.
Since multiplication by $\eta$ induces an involution
on $\widehat{PQR}$ interchanging the two classes by
Lemma~\ref{lem:switch-halfarches-six}, there is at
most one with endomorphism ring $\OF[\sqrt{-\ell}]$
as well.
\end{proof}

\begin{corollary}\label{midpoint}
Let $M$ be the point of $\widehat{PQR}$ with parameter
$d/u$. Then $R$ and $M$ are CM points, and the two real
CM points of Theorem~\ref{prop:two-real-CM-six} lie on
opposite sides of $M$.
\end{corollary}

\begin{proof}
Since $A_R$ fixes $\widetilde R$, $A_R^2=I$ and
$\Tr(A_R)=0$, the endomorphism algebra of the abelian
variety corresponding to $R$ contains
$F[A_R]\simeq F\times F$, of dimension $12$ over $\Q$.
Thus $R$ is a CM point.

The value $t=d/u$ occurs when $X=d$ and $Z=u$, whence
\[
 \det M(d,u)=\pi_7u^2-ud^2=2ud.
\]
Since $2ud$ is totally positive and has valuation one
at every prime of $F$ above $2$, $F(\sqrt{-2ud})$ is
a quadratic CM extension of $F$. Thus $M$ is a CM
point by the same argument as in
\cite[Proposition~4.20]{LMPT}.

Finally, since $d/u=1-\sqrt{1-r^2}$ is the unique
fixed point of the decreasing involution of Lemma~\ref{lem:switch-halfarches-six},
the two real CM points of
Theorem~\ref{prop:two-real-CM-six} lie on opposite
sides of $M$.
\end{proof}

\section{Equidistribution of real CM points}\label{sec:equidistribution}

The main result in this section is Theorem~\ref{thm:equid-seven},
which proves that the real CM points of
Theorem~\ref{prop:two-real-CM-six} are dense on the arch
$\widehat{PQR}$ in the Euclidean topology, even when we
require finitely many prescribed rational primes to split
in each $\Q(\sqrt{-\ell})/\Q$, which will be necessary for our final argument. The point of departure for us is the following theorem of
Hecke.

\begin{theorem}[Hecke, {\cite[Ch.~XV, \S5, Theorem~6]{lang}}]
\label{thm:hecke-lang-seven}
Let $K$ be a number field, $J_K$ its group of id\`eles,
and $J_K^0$ the subgroup of id\`eles of norm one.
Let $P$ be the set of finite primes of $K$. Let $\tau:P\to J_K$ be the following map. For each
$\mathfrak p$, select a prime element $\pi_{\mathfrak p}$
in $K_{v_{\mathfrak p}}^\times$ and let $\tau(\mathfrak p)$
be the id\`ele having component $1$ at all $v$ except
$v_{\mathfrak p}$, at which it has component
$\pi_{\mathfrak p}$. We view $P$ as filtered by the
sets $P_n$ consisting of those $\mathfrak p$ such that
$\Nm\mathfrak p\leq n$. Let $G$ be a compact commutative group, and let
$\sigma:J_K\to G$ be a continuous homomorphism such that
$\sigma(J_K^0)=G$ and whose kernel contains $K^\times$.
Let $\lambda=\sigma\circ\tau$. Then $P$ is
$\lambda$-equidistributed in $G$.
\end{theorem}

Following \cite[\S7]{LMPT}, we will construct two characters: an archimedean character
$\sigma_A$ which will allow us to locate a real CM point on $\widehat{PQR}$, and a non-archimedean character $\sigma_{NA}$ which will allow us to control the splitting
conditions on $\ell$. Applying Theorem~\ref{thm:hecke-lang-seven} with
$\sigma=\sigma_A\times\sigma_{NA}$ and
$G=\operatorname{Im}(\sigma)$ will yield the desired
density result.

\subsection{Archimedean character}

For a number field $K$, we denote by $J_K^\infty$ the
subgroup of $J_K$ consisting of those id\`eles having
components which are units at the finite primes and $1$
at the infinite places. Recall from Lemma~\ref{lem:L-arithmetic} that
$L=F_0(\sqrt d)=\Q(\sqrt d)$ and that
$\eta=u+(1+\theta)\sqrt d$ has relative norm one.
Following \cite[Ch.~XV, \S5, Example~3]{lang} and
\cite[\S7.1]{LMPT}, we first construct a homomorphism
$J_L\to S^1$.

The field $L$ has two real embeddings and two pairs of
complex embeddings. Write
\[
 L_\infty^\times\simeq
 \R^\times\times\R^\times\times\C^\times\times\C^\times,
\]
where the first real embedding is $\sqrt d\mapsto\sqrt d$
and the second is $\sqrt d\mapsto-\sqrt d$, and
consider the continuous homomorphism
\[
 \varphi:L_\infty^\times\longrightarrow\R_{>0},
 \qquad
 (x_1,x_2,z_1,z_2)\longmapsto
 \left|{x_2}/{x_1}\right|.
\]
Note that $\varphi(\OFz^\times)=1$, and also put $\varepsilon=\varphi(\eta)=\eta^{-2}.$ By Lemma~\ref{lem:L-arithmetic}(2), $\varphi$ induces
a continuous homomorphism
\[
 \overline\varphi:L_\infty^\times/\OO_L^\times
 \longrightarrow\R_{>0}/\varepsilon^\Z\simeq S^1.
\]
Because $L$ has class number one, the natural injection
$L_\infty^\times\hookrightarrow J_L$ induces a canonical isomorphism
\[
 j:L_\infty^\times/\OO_L^\times\xrightarrow{\sim}
 J_L/L^\times J_L^\infty.
\]
Let $\pi_\infty:J_L\to J_L/L^\times J_L^\infty$
denote the natural projection. Composing altogether, we get the following map $\psi=\overline\varphi\circ j^{-1}\circ\pi_\infty$,
\[
\begin{tikzcd}[column sep=2em]
\psi:J_L
\arrow[r, two heads, "\pi_\infty"']
& J_L/L^\times J_L^\infty
\arrow[r, "\simeq", "j^{-1}"']
& L_\infty^\times/\OO_L^\times
\arrow[r, two heads, "\overline\varphi"']
& \R_{>0}/\varepsilon^\Z \simeq S^1.
\end{tikzcd}
\]

Since our auxiliary rational primes $\ell$ are inert
in $F_0/\Q$, the primes of $L$ above $\ell$ which give
rise to our real CM points have absolute degree three
and hence form a set of density zero. We therefore
introduce an auxiliary field $L'$ over which we can
apply Hecke's theorem to primes of absolute degree one
and recover the corresponding primes of $L$ by extending
to $\widetilde L$ and taking relative norms down to $L$. Let $\widetilde L$ be the Galois closure of $L$, i.e. the splitting field of $T^6-7T^2-7$
over $\Q$. To compute its Galois group, note the three conjugates of $d$ are independent
in $F_0^\times/F_0^{\times2}$. Indeed, each conjugate
and the product of any two conjugates have a negative
real conjugate, and the product of all three is $7$,
which is not a square in $F_0$. Thus $\Gal(\widetilde L/\Q)\simeq C_2^3\rtimes C_3,$
where a generator $\omega$ of $C_3$ permutes the three
square roots cyclically. Put $L'=\widetilde L^{\langle\omega\rangle}.$
Then $[L':\Q]=8$ and $\widetilde L=L'F_0$, since
$\omega$ restricts to a generator of $\Gal(F_0/\Q)$.

\begin{defi}\label{def:arch-seven}
Let $\iota_{L'}:J_{L'}\hookrightarrow J_{\widetilde L}$
denote the natural inclusion. Define the archimedean
character $\sigma_A=\psi\circ\Nm_{\widetilde L/L}\circ\iota_{L'}$,
\begin{equation}\label{eq:psiB-seven}
\begin{tikzcd}[column sep=2em]
\sigma_A\colon J_{L'}
\arrow[r,"\iota_{L'}"] &
J_{\widetilde L}
\arrow[r,"\mathrm N_{\widetilde L/L}"] &
J_L
\arrow[r,"\psi"] &
S^1.
\end{tikzcd}
\end{equation}
\end{defi}

\begin{lemma}\label{lem:arch-seven}
The map $\sigma_A$ is a continuous homomorphism,  $\sigma_A(L'^\times)=1$, and $\sigma_A(J_{L'}^0)=S^1$.
\end{lemma}

\begin{proof}
The map is continuous by construction. For the second claim, since $\Nm_{\widetilde L/L}(L'^\times)\subseteq L^\times$
and by construction $\psi(L^\times)=1$, we have $\sigma_A(L'^\times)=1$. For the third claim, we in fact show the stronger result that the norm-one id\`eles with trivial finite components surjects onto $S^1$. We know since $L'$ and $F_0$ are linearly disjoint over $\Q$,
each embedding of $L'$ extends uniquely to an embedding
of $\widetilde L$ fixing $F_0$, hence the eight embeddings
of $L'$ correspond to the eight choices of signs of the
three square roots. Since only the first square root
$\sqrt d$ is real, complex conjugation swaps the signs of the other two conjugates and fixes none of the eight embeddings, so $L'$ has four pairs of complex embeddings, whence
\[
 L_\infty^{\prime\times}\simeq
 \C^\times\times\C^\times\times\C^\times\times\C^\times.
\]
Order these four places so that the extensions fixing
$F_0$ of the first two fix $\sqrt d$ and those of the
last two send $\sqrt d\mapsto-\sqrt d$. For any
$s\in\R_{>0}$, consider the id\`ele in $J_{L'}$ with
infinite components $(1,s^{-1/4},s^{1/4},1)$ and finite
components all equal to $1$. In particular, it has norm
$s^{-1/2}s^{1/2}=1$, so is in $J_{L'}^0$. Grouping the infinite places of $\widetilde L$ according
to the four infinite places of $L$ lying below them,
and viewing only the infinite components, we thus have under $\sigma_A$,
\[
\begin{aligned}
(1,s^{-1/4},s^{1/4},1)
 &\xmapsto{\makebox[2em]{$\scriptstyle\iota_{L'}$}}
 \bigl((1,s^{-1/4}),(s^{1/4},1),
 (1,s^{-1/4},s^{1/4},1),
 (1,s^{-1/4},s^{1/4},1)\bigr)\\
 &\xmapsto{\makebox[2em]{$\scriptstyle\Nm_{\widetilde L/L}$}}
 (s^{-1/2},s^{1/2},1,1)\\
 &\xmapsto{\makebox[2em]{$\scriptstyle\psi$}}
 \left[\frac{s^{1/2}}{s^{-1/2}}\right]=[s] \in S^1.
\end{aligned}
\]
Indeed, each complex place of $L'$ has three places
of $\widetilde L$ above it, one above each $\tau_j$, and because $\tau_j(d)<0$ for $j=2,3$, only the one above
$\tau_1$ restricts to a real place of $L$.
The norm map follows from our ordering and $\Nm_{\C/\R}(z)=|z|^2$, and the last map from the definition of $\psi$.
\end{proof}

\subsection{Non-archimedean character}

For the remainder of this section, we no longer impose
Assumption~\ref{ass:ell} on $\ell$. We consider the cyclotomic extension $\Q(\zeta_{56})$
and the quadratic extensions $\Q(\sqrt p)$ for rational
primes $p\neq2,7$. Let $C_2=\{1,-1\}$ be the cyclic
group of order two. We denote Artin's reciprocity maps
for these extensions by
\[
 \chi:J_\Q\longrightarrow
 \Gal(\Q(\zeta_{56})/\Q)\simeq(\Z/56\Z)^\times,\qquad
 \chi_p:J_\Q\longrightarrow
 \Gal(\Q(\sqrt p)/\Q)\simeq C_2,
\]
respectively. Let $\mathcal S$ be a finite set of rational primes.
Since $2$ and $7$ split in $\Q(\sqrt{-\ell})/\Q$
for every prime $\ell\equiv31\pmod{56}$, we may and do assume
that $2,7\notin\mathcal S$.

\begin{defi}\label{def:nonarch-seven}
Let
\[
 \mathcal X_{\mathcal S}=\chi\times\chi_{\mathcal S}:
 J_\Q\longrightarrow
 (\Z/56\Z)^\times\times C_2^{|\mathcal S|},
 \qquad
 \chi_{\mathcal S}=\prod_{p\in\mathcal S}\chi_p.
\]
Define the non-archimedean character
\begin{equation}\label{eq:nabla-seven}
 \sigma_{NA}=\mathcal X_{\mathcal S}\circ\Nm_{L'/\Q}:
 J_{L'}\longrightarrow
 (\Z/56\Z)^\times\times C_2^{|\mathcal S|},
\end{equation}
\end{defi}

Recall the id\`ele $\tau(-)$ defined in Theorem~\ref{thm:hecke-lang-seven}. We take $\ell$ as the uniformizer of $(\ell)$ in $\Q$.

\begin{lemma}\label{lem:finite-seven}
Let $\ell$ be a rational prime such that
$\ell\notin\mathcal S\cup\{2,7\}$. Then
\begin{enumerate}
    \item $\chi(\tau(\ell))=31$ if and only if
    $\ell\equiv31\pmod{56}$. In this case, $(\ell)$
    splits completely in $\widetilde L/F_0$ and
    $q_{Q,P}$ represents $\ell$.
    \item $\mathcal X_{\mathcal S}(\tau(\ell))
    =(31,\mathbf{1}_{\mathcal S})$
    if and only if $\chi(\tau(\ell))=31$ and all
    $p\in\mathcal S$ split in $\Q(\sqrt{-\ell})/\Q$.
\end{enumerate}
\end{lemma}

\begin{proof}

(1) By definition, $\chi(\tau(\ell))=\ell\bmod56$.
By Proposition~\ref{cor:rational-ell-splitting},
if $\ell\equiv31\pmod{56}$, then $q_{Q,P}$
represents $\ell$ and $(\ell)$ splits in $L/F_0$.
Since $(\ell)$ is invariant under $\Gal(F_0/\Q)$,
it splits in each of the conjugates of $L/F_0$,
hence completely in $\widetilde L/F_0$. \hfill\\
\vspace{-1em}

\noindent (2) By definition,
$\mathcal X_{\mathcal S}(\tau(\ell))
=(31,\mathbf{1}_{\mathcal S})$
if and only if $\chi(\tau(\ell))=31$ and
$\chi_p(\tau(\ell))=1$ for all $p\in\mathcal S$.
Since $\ell\equiv-1\pmod4$ when $\chi(\tau(\ell))=31$,
quadratic reciprocity gives
\[
 \chi_p(\tau(\ell))=\leg p\ell=\leg{-\ell}p.
\]
Thus the latter condition is equivalent to each
$p\in\mathcal S$ splitting in $\Q(\sqrt{-\ell})/\Q$.
\end{proof}

Let $\mathcal P_{L'}$ denote the set of prime ideals
of $\OO_{L'}$ away from $\mathcal S\cup\{2,7\}$.

\begin{lemma}\label{lem:finite-image-seven}
Let $\mathfrak p\in\mathcal P_{L'}$ be a prime of absolute
degree one and put $\ell=\Nm_{L'/\Q}(\mathfrak p)$. Then $\sigma_{NA}(\tau(\mathfrak p))
 =\mathcal X_{\mathcal S}(\tau(\ell)).$ Furthermore,
$(31,\mathbf{1}_{\mathcal S})\in\sigma_{NA}(J_{L'})$.
\end{lemma}

\begin{proof}
Since $\mathfrak p$ has norm $\ell$, the id\`eles
$\Nm_{L'/\Q}(\tau(\mathfrak p))$ and $\tau(\ell)$ differ
by an $\ell$-adic unit. By local class field theory,
the Artin map of an unramified extension is trivial on
local units. As $\mathcal X_{\mathcal S}$
is unramified at $\ell$ (because $\ell\not\in \mathcal S\cup \{2,7\}$), this proves the first assertion.

By the Chinese remainder theorem and Dirichlet's theorem,
there exists a rational prime $\ell$ such that $ \ell\equiv31\pmod{56}$ and $\ell\equiv-1\pmod p$ for all $p\in\mathcal S$. By Lemma~\ref{lem:finite-seven},
$\mathcal X_{\mathcal S}(\tau(\ell))
=(31,\mathbf{1}_{\mathcal S})$
and $(\ell)$ splits completely in $\widetilde L/F_0$.
Since $\ell$ is inert in $F_0/\Q$, the decomposition
group of any prime of $\widetilde L$ above $\ell$ has
order three and is therefore conjugate to
$\langle\omega\rangle$ by Sylow's theorem. Thus, after
conjugating if necessary, we may choose a prime
$\mathfrak P$ above $\ell$ with decomposition group
$\langle\omega\rangle=\Gal(\widetilde L/L')$ whose restriction $\mathfrak p=\mathfrak P \cap \mathcal O_{L'}$ is
inert in $\widetilde L/L'$ and hence has absolute
degree one by multiplicativity of residue degrees.
By the first assertion, we then get $ \sigma_{NA}(\tau(\mathfrak p))
 =\mathcal X_{\mathcal S}(\tau(\ell))
 =(31,\mathbf{1}_{\mathcal S}).$
\end{proof}

\subsection{Equidistribution theorem}

We deduce the following from
Theorem~\ref{thm:hecke-lang-seven}.

\begin{theorem}\label{thm:equid-seven}
Given any finite set $\mathcal S$ of rational primes,
there exists a set $\Lambda$ of rational primes such that
\begin{enumerate}
    \item For any $\ell\in\Lambda$,
    \begin{itemize}
        \item $\ell\equiv31\pmod{56}$,
        \item $\ell$ is representable by the quadratic
        form $q_{Q,P}$,
        \item each prime $p\in\mathcal S$ splits in
        the extension $\Q(\sqrt{-\ell})/\Q$.
    \end{itemize}
    \item For any $t_0\in(-r,r)\subset \R$ and $\delta>0$,
    there exists $\ell\in\Lambda$
    and $X,Z\in\OFz$ such that
    \begin{itemize}
        \item $\pi_7Z^2-uX^2=\ell$,
        \item $|X/Z-t_0|<\delta$.
    \end{itemize}
\end{enumerate}

\end{theorem}

\begin{proof}
We may assume that $2,7\notin\mathcal S$.
Let $\Lambda$ be the set of norms of primes
$\mathfrak p\in\mathcal P_{L'}$ of absolute degree one
satisfying $\sigma_{NA}(\tau(\mathfrak p))
=(31,\mathbf{1}_{\mathcal S})$.
Then (1) follows from Lemmas~\ref{lem:finite-seven}
and~\ref{lem:finite-image-seven}.

For (2) first apply Theorem~\ref{thm:hecke-lang-seven} with
$K=L'$, $P$ the set of prime ideals of $L'$,
\[
 \sigma=\sigma_A\times\sigma_{NA}:
 J_{L'}\longrightarrow
 S^1\times(\Z/56\Z)^\times\times C_2^{|\mathcal S|},
\]
and $G=\operatorname{Im}(\sigma)$, where $\sigma_A$
and $\sigma_{NA}$ are given in \eqref{eq:psiB-seven}
and \eqref{eq:nabla-seven}, respectively. We verify the hypotheses. By Lemma~\ref{lem:arch-seven}
and Artin reciprocity, $\sigma$ is continuous and
trivial on $L'^\times$. Since
$\Nm_{L'/\Q}(L_\infty^{\prime\times})=\R_{>0}$,
Artin reciprocity also gives
$\sigma_{NA}(L_\infty^{\prime\times})=1$.
Thus, as $J_{L'}=J_{L'}^0L_\infty^{\prime\times}$,
we have $\sigma_{NA}(J_{L'}^0)=\sigma_{NA}(J_{L'})$.
Moreover, by the proof of Lemma~\ref{lem:arch-seven},
$\sigma_A(L_\infty^{\prime\times}\cap J_{L'}^0)=S^1$.
Consequently,
$\sigma(J_{L'}^0)=S^1\times\sigma_{NA}(J_{L'})=G$,
which is compact and commutative. By Theorem~\ref{thm:hecke-lang-seven}, the prime ideals
of $L'$ are equidistributed in $G$ with respect to
$\lambda=\sigma\circ\tau$, hence since $(31,\mathbf{1}_{\mathcal S})\in\sigma_{NA}(J_{L'})$ by
Lemma~\ref{lem:finite-image-seven}, the values
$\sigma_A(\tau(\mathfrak p))$ for $\mathfrak p$
as in (1) are equidistributed in $S^1$.

To transfer from these primes to primes of $L$ and hence
real CM points, recall from the proof of
Lemma~\ref{lem:finite-image-seven} that $\mathfrak p$
is inert in $\widetilde L/L'$. Since $(\ell)$ splits
completely in $\widetilde L/F_0$ by
Lemma~\ref{lem:finite-seven}(1),
$\mathfrak q=\Nm_{\widetilde L/L}
(\mathfrak p\OO_{\widetilde L})$
is a prime ideal of $L$ above $(\ell)$.
By the proof of Proposition~\ref{cor:rational-ell-splitting},
we may choose a generator $z=X+rZ$ of $\mathfrak q$,
with $X,Z\in\OFz$, such that $-u\Nm_{L/F_0}(z)=\pi_7Z^2-uX^2=\ell.$

Using the definition of $\sigma_A$ and the fact that
$\psi(L^\times)=1$, we compute
\[
 \sigma_A(\tau(\mathfrak p))
 =\psi\bigl(\Nm_{\widetilde L/L}
 (\iota_{L'}(\tau(\mathfrak p)))\bigr)
 =\varphi(z^{-1})
 =\left|\frac{X+rZ}{X-rZ}\right|
 \quad\text{in }\R_{>0}/\varepsilon^\Z.
\]
Thus the values $\left|{X+rZ}/{X-rZ}\right|$
are equidistributed in $\R_{>0}/\varepsilon^\Z$.
Multiplying $z$ by $\eta^n$ preserves its relative norm and
multiplies the ratio by $\varepsilon^{-n}$. Thus the ratios
are dense in $\R_{>0}$. Since $t\mapsto(r+t)/(r-t)$ is a
homeomorphism from $(-r,r)$ to $\R_{>0}$,
the values $X/Z$, as $X,Z\in\OFz$ range
over the solutions of $\pi_7Z^2-uX^2=\ell$ for
$\ell\in\Lambda$, are dense in $(-r,r)$.
\end{proof}

\section{Square congruences}\label{sec:local}

The main result of this section is
Theorem~\ref{prop:local-squares-seven}, in which
we establish that certain polynomials obtained from the CM class
polynomials defined below are squares modulo $\ell$. Following \cite[\S9]{LMPT},
we show that the roots of each class polynomial
occur in pairs with the same reduction modulo $\ell$,
apart from a unique exceptional root, whose reduction
we determine explicitly. These congruences will be
used in the final argument to produce primes of basic
reduction via quadratic reciprocity.

For completeness, we first restate the results of \cite[\S9.1]{LMPT} in our setting, whose proofs carry over more or less verbatim. Over $\OFz[1/42]$, consider the family of curves over
$\P^1$ given by the affine equation
$C_t:y^7=x(x-1)(x-t)$, with
$t\in\P^1\setminus\{0,1,\infty\}$, and the map
$J:\P^1\to\P^1$ given by $ t\longmapsto J(t)=\frac{(t^2-t+1)^3}{t^2(t-1)^2}.$ Let $\mathrm{Sh}$
denote the PEL type moduli space defined in Section~\ref{sec:CM-uniqueness}.
Note that $\mathrm{Sh}$ is connected by
\cite[Lemma~2.4]{LMPT}.

By \cite[Lemma~2.2]{LMPT}, the map which associates
the isomorphism class of the curve $C_t$ to $J(t)$
defines an isomorphism between the coarse moduli space
associated to $\mathrm{Sh}$ and $\P^1_{\OF[1/42]}$.
In the following, we use this isomorphism to identify
the coarse moduli space associated to $\mathrm{Sh}$ and
the $J$-line $\P^1_{\OF[1/42]}$. Note that the special
points $P,Q,R$ from Section~\ref{sec:triangle} map
respectively to $J_P:=\infty$, $J_Q:=0$, and
$J_R:=c:=27/4$ in $\P^1(F_0)$.

\begin{remark}
As in \cite[\S9.1, footnotes~6--7]{LMPT}, by the theory
of canonical integral models, $\mathrm{Sh}$ has a smooth
proper integral model over $\OF[1/42]$, which we also
denote by $\mathrm{Sh}$. Its coarse moduli space is smooth,
and the isomorphism with $\P^1$ over $F$ extends over
$\OF[1/42]$.
\end{remark}

\begin{notation}\label{not:local-seven}
Let $\ell\equiv31\pmod{56}$ be prime. Recall that
$\ell$ is inert in $F/\Q$ by Lemma~\ref{lemma1}.
We identify the residue fields of $\OFz$ and $\OF$
modulo $(\ell)$ with $\F_{\ell^3}$ and $\F_{\ell^6}$,
respectively, in $\overline{\F}_\ell$.

In this section, by an automorphism of an abelian
variety, we always mean an automorphism compatible
with the given polarization. Also, an endomorphism
of an abelian variety $A$ over $k$ means a geometric
endomorphism, namely an endomorphism of $A_{\bar k}$.
\end{notation}

\begin{defi}\label{def:cycles-seven}
Let $\ell$ be as in Notation~\ref{not:local-seven}.
Let $E=F(\sqrt{-\ell})$ and let $\Phi$ denote the
CM type of $E$ defined in \eqref{eq:CMtype-seven}.

Define $Z(\ell)$ \textup{(}resp. $\widetilde Z(\ell)$\textup{)}
to be the divisor of the $J$-line $\P^1_F$ whose
support consists of abelian varieties of CM type
$(E,\Phi)$, with complex multiplication by $\OO_E$
(resp. $\OF[\sqrt{-\ell}]$) (each point has
multiplicity one). We denote by $P_\ell(X)$
\textup{(}resp. $\widetilde P_\ell(X)$\textup{)}
the unique monic separable polynomial in $F[x]$ satisfying $ Z(P_\ell(X))=Z(\ell)$ (resp. $ Z(\widetilde P_\ell(X))=\widetilde Z(\ell)).$

By definition, $Z(\ell)\subseteq\widetilde Z(\ell)$
and hence $P_\ell(X)$ divides $\widetilde P_\ell(X)$.
We write $W(\ell)=\widetilde Z(\ell)\setminus Z(\ell)$
and $Q_\ell(X)\in F[x]$ for the unique monic separable
polynomial satisfying $Z(Q_\ell(X))=W(\ell)$. Thus $ \widetilde P_\ell(X)=P_\ell(X)Q_\ell(X).$
\end{defi}
We use the notations and assumptions as in
Definition~\ref{def:cycles-seven} from here on out.
\begin{lemma}\label{lem:cycles-rational}
The cycles $Z(\ell)$ and $W(\ell)$ are defined
over $\Q$, and hence $P_\ell(X),Q_\ell(X)\in\Q[X]$.
\end{lemma}

\begin{proof}
As in \cite[Lemma~9.3]{LMPT}, a point $z$ representing
$A_z$ is in the cycle $\widetilde Z(\ell)$ if and only
if $A_z$ admits an endomorphism $s$ such that
$s\circ s=-\ell\in\End(A_z)$ and $s$ commutes with
the $\OF$-action on $A_z$; furthermore, $z$ is in
$Z(\ell)$ if and only if $A_z$ admits an endomorphism
$s$ as above such that
$(\mathrm{Id}+s)/2\in\End(A_z)\subset\End^0(A_z)$.
Any element of $\Gal(\overline\Q/\Q)$ fixes $\ell$, thus fixes both cycles.
\end{proof}

\begin{lemma}\label{field}
Each closed point of $Z(\ell)$ is defined over the
Hilbert class field of $E=F(\sqrt{-\ell})$.
Each closed point of $W(\ell)$ is defined over the
ring class field $K$ of the order $\OF[\sqrt{-\ell}]$
of $E$.
\end{lemma}

\begin{proof}
By the theory of complex multiplication \cite[Theorem~9.17]{Milne}, the fields of moduli of
the polarized CM abelian varieties (here part of the
data is the embedding of $E$ into $\End^0$) in $Z(\ell)$
\textup{(}resp. $W(\ell)$\textup{)} are contained in the
Hilbert class field of $E$ \textup{(}resp. the ring
class field of the order $\OF[\sqrt{-\ell}]$ of $E$\textup{)}.
Thus we obtain the desired statements by the moduli
interpretation of $\mathrm{Sh}$.
\end{proof}

We deduce the following statement from
Theorem~\ref{prop:two-real-CM-six} and
Lemma~\ref{lem:cycles-rational}.

\begin{lemma}\label{cycles}
The polynomial $P_\ell(X)$ has a unique real root
and odd degree. That is, $\#Z(\ell)(\R)=1$ and
$\#Z(\ell)(\overline\Q)$ is odd.

The polynomial $Q_\ell(X)$ has a unique real root
and odd degree. That is, $\#W(\ell)(\R)=1$ and
$\#W(\ell)(\overline\Q)$ is odd.
\end{lemma}

Now fix a prime $\mathfrak L$ of the ring class field $K$ above $\ell$.
By Lemma~\ref{field}, the roots of $P_\ell$ and $Q_\ell$
belong to $K$. Since $K/E$ is unramified away from $2$,
the inertia group at $\mathfrak L$ is of order two by
Lemma~\ref{lemma1}. Denote its nontrivial element by $\rho$. Then
$\rho(\sqrt{-\ell})=-\sqrt{-\ell}$, and since $\rho$
acts trivially on the residue field, $z$ and $\rho z$
have the same reduction. Thus the points of each cycle
occur in pairs, apart from
those fixed by $\rho$, which we call \emph{exceptional}.

\begin{lemma}\label{aut}
Let $A$ correspond to a geometric point of $\mathrm{Sh}$
in characteristic $p\nmid42$. Then
\[
 \mathrm{Aut}_{\OF}(A)/\mu_{14}\simeq
 \begin{cases}
 \Z/14\Z&\text{at }P,\\
 \Z/3\Z&\text{at }Q,\\
 \Z/2\Z&\text{at }R,\\
 \{1\}&\text{otherwise}.
 \end{cases}
\]
\end{lemma}

\begin{proof}
Suppose first that $A$
is not geometrically isomorphic to $A_P$. Then
$A=\Jac(C_t)$, where $C_t$ is a smooth curve.
Since $C_t$ has genus six and admits a degree three
map to $\P^1$ given by $(x,y)\mapsto y$, it is not
hyperelliptic. Thus, as in \cite[Lemma~9.10]{LMPT},
$\mathrm{Aut}(A)\simeq\{\pm1\}\times\mathrm{Aut}(C_t)$. The action of $\mu_7$ on $C_t$ induces the action of
$\OF$ on $A$. By the argument of
\cite[Proposition~2.1 and \S2.2.1]{LMPT}, the subgroup
of $\mathrm{Aut}(C_t)$ commuting with $\mu_7$ is
isomorphic to $\Z/7\Z$, $\Z/14\Z$, or $\Z/21\Z$,
with the last two cases occurring exactly for $C_R$
and $C_Q$, respectively.

It remains to consider $A_P$. By \cite[\S2.2.3]{LMPT},
$A_P=\Jac(D_1)\times\Jac(D_2)$ with the product
polarization, where $D_1,D_2$ have inertia types
$(1,1,5)$ and $(2,1,4)$, respectively. Since the
two factors have distinct $\OF$-signatures, no
$\OF$-linear automorphism of $A_P$ preserving the
polarization interchanges them. As above, an automorphism of $D_i$ commuting with
$\mu_7$ descends to an automorphism of $\P^1$
preserving the inertia type. For $D_2$, the three
branch points are necessarily fixed. For $D_1$,
the only nontrivial permutation of the branch points
is the interchange of $0$ and $1$, which is induced
by the hyperelliptic involution. Since this involution
acts as $-1$ on $\Jac(D_1)$, we have
$\mathrm{Aut}_{\OF}(\Jac(D_i))\simeq\mu_{14}$
for both $i=1,2$. 
\end{proof}

\begin{lemma}\label{fixed}
Every exceptional point reduces to $P$ or $R$.
\end{lemma}

\begin{proof}
Let $z$ be exceptional, i.e. $\rho z=z$, and let $(A,i)$ be the
corresponding CM abelian variety of type $(E,\Phi)$,
where $i:E\hookrightarrow\End^0(A)$ denotes the CM
action. Since $\rho z=z$, there exists a polarized
$\OF$-linear isomorphism $f:A^\rho\to A$.
Recall that $\End^0(A)=i(E)$ and that $\rho$
interchanges the two CM types compatible with the
given $\OF$-signature. Thus
\[
 f i(\sqrt{-\ell})^\rho f^{-1}
 =-i(\sqrt{-\ell}).
\]
Since $\rho$ belongs to inertia, we have
$\overline{A^\rho}=\overline A$. Let
$e\in\mathrm{Aut}_{\OF}(\overline A)$ and
$\alpha\in\End_{\OF}(\overline A)$ denote the
reductions of $f$ and $i(\sqrt{-\ell})$, respectively.
Then
\begin{equation}\label{anti}
 e\alpha=-\alpha e,\qquad
 \alpha^2=-\ell,\qquad \alpha^\dagger=-\alpha.
\end{equation}
Let $n$ be the order of $e$ modulo $\mu_{14}$.
Since $e^n\in\mu_{14}$, we have
$\alpha e^n=e^n\alpha=(-1)^n\alpha e^n$,
so $n$ must be even. By Lemma~\ref{aut}, this can only
occur if $\overline A$ corresponds to $P$ or $R$.
\end{proof}

\begin{proposition}\label{exceptional}
There is a unique exceptional point in $Z(\ell)$
\textup{(}resp. $W(\ell)$\textup{)}. It reduces to
$R$ \textup{(}resp. $P$\textup{)}.
\end{proposition}

\begin{proof}
By Lemma~\ref{cycles}, both cycles have odd cardinality,
so each contains at least one exceptional point.
By Lemma~\ref{fixed}, every exceptional point reduces
to $P$ or $R$.

Retain the notation of Lemma~\ref{fixed}. Recall that
$e\alpha=-\alpha e$, and that multiplying $e$ by an
element of $\mu_{14}$ does not affect this relation.
At $R$, by the proof of Lemma~\ref{aut}, we may
therefore take $e$ to be the extra involution of $A_R$.
At $P$, we may write $e=(1,v)$ with $v\in\mu_{14}$.
Comparing entries in $e\alpha=-\alpha e$, we see that
$\alpha$ interchanges the two factors of $A_P$ and
$v=-1$, since $\alpha$ is an isogeny. In particular, an exceptional point of $Z(\ell)$
cannot reduce to $P$. Indeed, otherwise the
endomorphism $(1+\sqrt{-\ell})/2\in\OO_E$ would
specialize to $(1+\alpha)/2$, whose diagonal entries
are both $1/2$, a contradiction.

It thus suffices to show that two exceptional points
with the same reduction coincide. Let $A_1,A_2$ be
the corresponding polarized abelian varieties of CM
type $(E,\Phi)$ with common reduction $\overline A$.
Let $\alpha_1,\alpha_2$ be the respective reductions
of $\sqrt{-\ell}$. By the above, both anticommute
with the same involution $e$. To apply the lifting result of
\cite[Proposition~7.42]{Milne}, we first show that
the two $\OF[\sqrt{-\ell}]$-actions on $\overline A$
are isomorphic, i.e., that $\alpha_1$ and $\alpha_2$
are conjugate under $\mathrm{Aut}_{\OF}(\overline A)$. As in \cite[Lemma~9.11]{LMPT}, put
$r=\alpha_1\alpha_2^{-1}=-\alpha_1\alpha_2/\ell$.
By \eqref{anti}, $r^\dagger r=1$ and $r$ commutes
with $e$.

We first claim that $r$ is integral, so that
$r\in\mathrm{Aut}_{\OF}(\overline A)$. Indeed, since $r$ commutes with $e$, it preserves
the two abelian subvarieties
$\overline A_\pm=\operatorname{im}(1\pm e)$.
These are interchanged up to isogeny by $\alpha_2$
and hence both have dimension three. Since
$[F:\Q]=6$, by \cite[Corollary~7.4]{Milne} we have
$\End_F^0(\overline A_\pm)=F$.
Thus $r$ acts on $\overline A_\pm$ by some
$r_\pm\in F$, respectively. Since $r^\dagger r=1$
and $\ell r=-\alpha_1\alpha_2$ is integral, we have
$r_\pm\overline{r_\pm}=1$ and $\ell r_\pm\in\OF$.
As $\ell$ is inert in $F/\Q$, the first equality
implies that $r_\pm$ have valuation zero at the
unique prime above $\ell$. Thus $r_\pm\in\OF^\times$.
It follows that
\[
 2r=r_+(1+e)+r_-(1-e)\in\End(\overline A).
\]
Since $\ell r$ is also integral and $\ell$ is odd,
$r$ is integral itself, proving the claim.

Now suppose first that $\overline A=A_R$. By
Lemma~\ref{aut}, every element of
$\mathrm{Aut}_{\OF}(\overline A)$ is either a scalar
in $\mu_{14}$ or a scalar multiple of $e$.
If $r=ve$ for some $v\in\mu_{14}$, then
$-\ell=\alpha_1^2=(ve\alpha_2)^2=\ell v^2$,
which is impossible since $-1$ is not a square in
$\mu_{14}$. Thus $r\in\mu_{14}$ and
$\alpha_1^2=r^2\alpha_2^2$ implies $r=\pm1$.
Hence $\alpha_1=\pm\alpha_2$, and the two signs
are conjugate by $e$. Suppose now that $\overline A=A_P$. Write
$r=(v,w)$ with $v,w\in\mu_{14}$.
Since $\alpha_2$ interchanges the two factors,
$\alpha_2r=(w,v)\alpha_2$. Thus
$-\ell=(r\alpha_2)^2=-\ell vw$, so $w=v^{-1}$
and $\alpha_1=(v,1)\alpha_2(v^{-1},1)$,
as desired.

So far, we have shown that the reductions of $A_1$
and $A_2$ are isomorphic as polarized abelian varieties
with an action of $\OF[\sqrt{-\ell}]$. It remains to
lift this isomorphism to characteristic zero. As $A_1$ and $A_2$ have the same CM type, by the
proof of \cite[Proposition~7.42]{Milne}, the reduction

\[
 \Hom_{\OO_E}(A_1,A_2)
 \xrightarrow{\sim}
 \Hom_{\OO_E}(\overline A_1,\overline A_2)
\]
is an isomorphism whenever both abelian varieties
have CM by the maximal order. This gives our full proposition immediately for the maximal order case.

For the non-maximal order $\OF[\sqrt{-\ell}]$, the
same holds at any prime of good reduction of residue
characteristic $p\ne2$. Indeed, since
$2\OO_E\subseteq\OF[\sqrt{-\ell}]$, passing from
the CM lattice $\Lambda$ to $\OO_E\Lambda$ gives
an isogeny with kernel killed by $2$. Thus the
reduction map is an isomorphism after tensoring
with $\Z[1/2]$ by the maximal order case. To see surjectivity integrally, let
$h\in\Hom_{\OF[\sqrt{-\ell}]}(\overline A_1,\overline A_2)$.
By the above, there exists an $\OF[\sqrt{-\ell}]$-linear
homomorphism $f:A_1\to A_2$ whose reduction is $2^nh$
for some $n\ge0$. Since $p\ne2$, reduction induces
an isomorphism on $2^n$-torsion. Thus $f$ vanishes on
$A_1[2^n]$ and hence factors through multiplication
by $2^n$, giving a lift of $h$.

Thus the isomorphism of the reductions and its inverse
lift to characteristic zero. By injectivity of
reduction, the lifts are inverse and preserve the
polarizations. Hence the two exceptional points
coincide.
\end{proof}

Later, when applying Proposition~\ref{exceptional}, it
is convenient to change the coordinate system, to
switch the points $R$ and $P$ while fixing $Q$. Let $\circ$ be the unique automorphism of $\P^1_\Q$
which fixes $J_Q$ and switches $J_R$ and $J_P$.
Concretely, $\circ$ is the fractional linear
transformation $x\mapsto x^\circ=\frac{cx}{x-c}$,
where $c=27/4$. Then
\begin{equation}\label{switch}
 x^\circ-y^\circ=\frac{-c^2(x-y)}{(x-c)(y-c)},
 \qquad x^\circ-c=\frac{c^2}{x-c}.
\end{equation}
In particular, if $p\ne2,3$, then
$\val_p(x-c)=-\val_p(x^\circ-c)$ since
$(x-c)(x^\circ-c)=c^2$. Denote by $Q_\ell^\circ(X)\in \Q[X]$ the monic polynomial
of degree $n=\deg Q_\ell$ whose roots are the images
under $\circ$ of the roots of $Q_\ell(X)$. Then
\[
 Q_\ell^\circ(X)=\frac{1}{Q_\ell(c)}(X-c)^n
 Q_\ell(X^\circ)\in\Q[X].
\]

Finally, we are in a position to show the square congruences. To clear denominators, let $a_\ell,b_\ell$ be the positive least common
multiples of the denominators of the coefficients of
$P_\ell(X),Q_\ell^\circ(X)$, respectively, and put
$A_\ell(X):=a_\ell P_\ell(X)$ and
$B_\ell(X):=b_\ell Q_\ell^\circ(X)$.

\begin{lemma}\label{poles}
Let $p\nmid42$ and let $\mathfrak P$ be a prime of
$K$ above $p$. Every root of $P_\ell(X)$ or
$Q_\ell^\circ(X)$ of negative $\mathfrak P$-valuation
has even $\mathfrak P$-valuation. Moreover,
$\val_p(a_\ell)$ and $\val_p(b_\ell)$ are even.
\end{lemma}

\begin{proof}
We follow \cite[Propositions~9.13--9.14]{LMPT}.
Write $v=\val_{\mathfrak P}$, normalized by
$v(K^\times)=\Z$. Let $\beta$ be a root of
$P_\ell(X)$ \textup{(}resp. $Q_\ell^\circ(X)$\textup{)}
with $v(\beta)<0$. Then the corresponding CM abelian
variety $A_\beta$ reduces to $A_P$
\textup{(}resp. $A_R$\textup{)}.

Choose a local parameter $t$ around $P$
\textup{(}resp. $R$\textup{)} on the smooth
Deligne--Mumford stack $\mathrm{Sh}$ above the coarse
moduli space, and let $t_\beta$ denote its value
at the corresponding deformation of $\overline A_\beta$.
We first show that $v(t_\beta)\in\Z$. Indeed, let $\sigma$ belong to the absolute inertia
group of $K_{\mathfrak P}$. Since $\sigma$ fixes $E$,
the abelian varieties $A_\beta$ and $A_\beta^\sigma$
have the same CM type. Moreover, since $\sigma$ acts
trivially on the residue field, their reductions agree
as polarized abelian varieties with
$\OF[\sqrt{-\ell}]$-action. By the lifting argument in the proof of
Proposition~\ref{exceptional}, the identity on the
special fiber lifts to a polarized $\OF$-linear
isomorphism $A_\beta^\sigma\to A_\beta$, so the two
are isomorphic as deformations of $\overline A_\beta$
compatible with its polarization and $\OF$-action.
Choosing $t$ over a finite unramified extension of
$K_{\mathfrak P}$, we obtain $\sigma(t_\beta)=t_\beta$
for every $\sigma$ in inertia. Hence $t_\beta$ lies
in the maximal unramified extension of
$K_{\mathfrak P}$ and $v(t_\beta)\in\Z$. As in \cite[(9.2)]{LMPT}, we then have, letting $\Gamma=\mathrm{Aut}_{\OF}(\overline A_\beta)/\mu_{14}$,
\[
 -v(\beta)=\#\Gamma\cdot v(t_\beta),
\]
and by Lemma~\ref{aut}, $\#\Gamma=14$ at $P$ and
$\#\Gamma=2$ at $R$, so in either case $v(\beta)$
is even. Let $(f,a_f)=(P_\ell,a_\ell)$ or
$(Q_\ell^\circ,b_\ell)$. Extending $v$ to polynomials
by taking the minimum valuation of their coefficients,
Gauss's lemma gives
\[
 0=v(a_ff)=v(a_f)+\sum_\beta\min\{0,v(\beta)\},
\]
since $a_ff$ is primitive. Thus
\begin{equation}\label{denom}
 e(\mathfrak P/p)\val_p(a_f)
 =-\sum_{v(\beta)<0}v(\beta).
\end{equation}
If $p\ne\ell$, then $e(\mathfrak P/p)=1$, so
$\val_p(a_f)$ is even. If $p=\ell$, then $e(\mathfrak P/p)=2$.
By Proposition~\ref{exceptional}, the unique
exceptional root of $f$ reduces to $c$.
Consequently, the roots of negative valuation occur
in inertia pairs of equal valuation. Since each such
valuation is even, the right-hand side of
\eqref{denom} is divisible by four, proving the
assertion.
\end{proof}

\begin{theorem}\label{prop:local-squares-seven}
Suppose $\leg3\ell=1$. Then $(X-c)A_\ell(X)$ and
$(X-c)B_\ell(X)$ are squares in $\F_\ell[X]$ upon
reduction modulo $\ell$.
\end{theorem}

\begin{proof}
We follow \cite[Proposition~9.15]{LMPT}. We prove the
assertion for $A_\ell(X)$, the proof for $B_\ell(X)$
being the same.

Write the denominator-clearing value as $a_\ell=\ell^ma'$ with $\ell\nmid a'$.
By Lemma~\ref{poles}, every prime occurring to odd
exponent in $a'$ is either $2,3,$ or $7$, so by Lemma~\ref{lemma1} and the hypothesis, $a'$ must be a square modulo $\ell$. It remains to show $\ell^m$ must be a square as well.

If $m=0$, we are done, so suppose $m>0$. Let $\beta_1,\beta_2$ be a conjugate
pair of roots of $P_\ell(X)$ of negative
$\mathfrak L$-valuation. By Lemma~\ref{poles},
$\val_{\mathfrak L}(\beta_1)
=\val_{\mathfrak L}(\beta_2)=-2n$
for some positive integer $n$. Since
$\val_{\mathfrak L}(\ell)=2$, the elements
$\delta_i=\ell^n\beta_i$ are $\mathfrak L$-adic units.
Since $\rho(\delta_1)=\delta_2$, we have
$\delta_1\equiv\delta_2\pmod{\mathfrak L}$. Hence
\[
 \ell^{2n}(X-\beta_1)(X-\beta_2)
 =(\ell^nX-\delta_1)(\ell^nX-\delta_2)
 \equiv\delta_1^2\pmod{\mathfrak L}.
\]
By \eqref{denom}, the product of the factors
$\ell^{2n}$ over all such pairs is precisely $\ell^m$.
By Proposition~\ref{exceptional}, the integral roots
also occur in conjugate pairs with identical reduction,
apart from the unique exceptional root which reduces
to $c$. Consequently, taking one reduced factor from
each pair gives a polynomial $G(X)$ such that
\[
 A_\ell(X)\equiv a'(X-c)G(X)^2\pmod{\mathfrak L}.
\]
Since Frobenius permutes the conjugate pairs, we have
$G(X)\in\F_\ell[X]$. Multiplying both sides by $X-c$,
we obtain
\[
 (X-c)A_\ell(X)\equiv
 a'\bigl((X-c)G(X)\bigr)^2\pmod\ell,
\]
which is a square in $\F_\ell[X]$ since $a'$ is a
square modulo $\ell$.
\end{proof}

\section{Proof of the main theorem}\label{sec:proof-main-seven}

We follow the argument of \cite[\S10]{LMPT}.

\begin{proof}[Proof of Theorem~\ref{thm:main}]
Suppose first that $\Jac(C_t)$ has CM. By Chebotarev
density, there are infinitely many rational primes $p$
of good reduction whose Frobenius acts as complex
conjugation on $F$ and the CM fields of the simple
factors of $\Jac(C_t)$. By the Shimura--Taniyama
formula, the reduction is supersingular, and hence
basic by \cite[Example~2.7]{LMPT} since
$p\equiv-1\pmod7$.

Henceforth suppose that $\Jac(C_t)$ does not have CM.
Put $j=J(t)$ and $K=\Q(j)\subseteq k$. Let
$j_1<\cdots<j_s$ be the real conjugates of $j$ and
put $n=\#\{i:j_i<c\}$. Since $\iota(j)<c$ by
hypothesis, we have $n\ge1$. Moreover, none of the
$j_i$ equals $c$ or $J(M)$, since both $R$ and $M$
are CM points by Corollary~\ref{midpoint}.

Let $\mathcal S$ be any finite set of rational primes
containing $2,3,7$, the primes below the places of bad
reduction of $\Jac(C_t)$, and those below the zeros
and poles of $j-c$. By \eqref{switch}, both $j-c$
and $j^\circ-c$ are units away from $\mathcal S$.
It suffices to show that $\Jac(C_t)$ has basic
reduction at a prime of $k$ above some
$p\notin\mathcal S$.

For each prime $\ell\equiv31\pmod{56}$, let
$\alpha_\ell$ and $\beta_\ell$ denote the unique
real roots of $P_\ell$ and $Q_\ell$, respectively.
Recall from Theorem~\ref{prop:two-real-CM-six}
and Lemma~\ref{lem:switch-halfarches-six} that
$\alpha_\ell,\beta_\ell\in(-\infty,c)$ are interchanged
by a decreasing involution with unique fixed point
$J(M)$.

We claim that there exists a prime
$\ell\equiv31\pmod{56}$ such that every
$p\in\mathcal S$ splits in $\Q(\sqrt{-\ell})/\Q$
and at least one of
$\Nm_{K/\Q}((j-c)A_\ell(j))$ and
$\Nm_{K/\Q}((j^\circ-c)B_\ell(j^\circ))$
is negative.

Indeed, neither norm vanishes since $\Jac(C_t)$
does not have CM. Each pair of complex conjugate
embeddings contributes a positive factor to either
norm. Since $A_\ell$ and $B_\ell$ have positive
leading coefficients and unique simple real roots
$\alpha_\ell$ and $\beta_\ell^\circ$, respectively,
we have
\begin{align*}
 (j_i-c)A_\ell(j_i)<0
 &\iff \alpha_\ell<j_i<c,\\
 (j_i^\circ-c)B_\ell(j_i^\circ)<0
 &\iff \beta_\ell^\circ<j_i^\circ<c \iff j_i<\beta_\ell,
\end{align*}
where the last equivalence follows from \eqref{switch}.
Thus it suffices to arrange that one of $ \#\{i:\alpha_\ell<j_i<c\}$ or $\#\{i:j_i<\beta_\ell\}$ is odd.

By Theorem~\ref{thm:equid-seven} and
Lemma~\ref{lem:arch-segment-seven}, we may choose
$\ell$ satisfying the prescribed splitting conditions
with one of $\alpha_\ell,\beta_\ell$ in any given
open subinterval of $(-\infty,c)$.

If $n$ is odd, choose an open interval about
$J(M)$ containing none of the $j_i$. Since the
involution interchanging $\alpha_\ell$ and $\beta_\ell$
is continuous and fixes $J(M)$, we may choose $\ell$
so that both lie in this interval. Thus the two cardinalities above sum to $n$, so exactly one is odd.

If $n$ is even, $n\ge2$, so choose $\ell$ so that
one of $\alpha_\ell,\beta_\ell$ lies in the interval $(j_1,j_2)$. If $\alpha_\ell$ does, the first cardinality is $n-1$, and if $\beta_\ell$ does, the second is $1$. So in all cases, we have one of  $ \#\{i:\alpha_\ell<j_i<c\}$ or $\#\{i:j_i<\beta_\ell\}$ is odd.

Thus for
$(x,F_\ell)=(j,A_\ell)$ or $(j^\circ,B_\ell)$,
we may write the desired norm in lowest terms as
\[
 \Nm_{K/\Q}\big((x-c)F_\ell(x)\big)
 =-\frac{a}{b},
 \qquad a,b\in\Z_{>0},\quad \gcd(a,b)=1.
\]
Since $F_\ell\in\Z[X]$ and $x,c$ are integral away
from $\mathcal S$, every prime dividing $b$ belongs
to $\mathcal S$. By our choice of $\ell$, every
$p\in\mathcal S$ splits in $\Q(\sqrt{-\ell})/\Q$,
so $\ell\notin\mathcal S$ and $\leg p\ell=1$ for
all $p\in\mathcal S$ by Lemma~\ref{lemma1}.
In particular, $\leg b\ell=1$ and $\leg3\ell=1$.
Since $x$ is integral at every prime above $\ell$,
evaluating the congruence of
Theorem~\ref{prop:local-squares-seven} at $x$ and
taking norms shows that $-a/b$ is a square modulo $\ell$.

We now show that some prime $p\mid a$ does not split
in $\Q(\sqrt{-\ell})/\Q$. If $\ell\mid a$, take $p=\ell$. Otherwise, since
$\ell\equiv3\pmod4$, we have
\[
 1=\leg{-1}\ell\leg a\ell\leg b\ell
 =-\leg a\ell.
\]
Hence some prime $p\mid a$ satisfies $\leg p\ell=-1$.
In either case, $p\notin\mathcal S$ and $p$ does not
split in $\Q(\sqrt{-\ell})/\Q$ by Lemma~\ref{lemma1}.

Since $p\mid a$, there exists a prime $\fp$ of $K$
above $p$ such that $\val_\fp((x-c)F_\ell(x))>0$.
By our choice of $\mathcal S$, $x-c$ is a unit at
$\fp$, so $\val_\fp(F_\ell(x))>0$.

Write $F_\ell=a_ff$ as in the proof of
Lemma~\ref{poles} and extend $\val_\fp$ to a valuation
$v$ on a splitting field of $f$ over $K$.
Since $x$ is integral at $\fp$, we have
$v(x-\beta)=v(\beta)$ whenever $v(\beta)<0$.
Thus by \eqref{denom},
\[
 0<v(F_\ell(x))
 =v(a_f)+\sum_\beta v(x-\beta)
 =\sum_{v(\beta)\ge0}v(x-\beta),
\]
where $\beta$ ranges over the roots of $f$.
Hence $x$ and some root of $f$ have the same
reduction.

Since $p\nmid42$, the map $\circ$ induces an
automorphism of $\P^1$ modulo $p$. Thus in either
case $j$ has the same reduction as a root of
$P_\ell$ or $Q_\ell$. By the moduli interpretation
of $\mathrm{Sh}$, after passing to a common finite
extension containing $F$, the reduction of
$\Jac(C_t)$ is geometrically isomorphic to that
of an abelian variety in $Z(\ell)$ or $W(\ell)$.
Since $p$ does not split in $\Q(\sqrt{-\ell})/\Q$,
this reduction is basic by Theorem~\ref{prop:CM-basic}.

Hence $\Jac(C_t)$ has basic reduction at a prime
of $k$ above $\fp$. Since $\mathcal S$ was arbitrary,
the theorem follows.
\end{proof}

\section{Distribution of primes of basic reduction}
\label{sec:FM}

In our proof of Theorem~\ref{thm:main}, given a
finite set of rational primes $\mathcal S$, we produced
a rational prime $p\notin\mathcal S$ such that
$\Jac(C_t)$ has basic reduction at a prime of $k$
above $p$. In this section, we make this argument
effective under GRH by controlling the sizes of
$\ell$ and $p$, following Fouvry and Murty
\cite{FM}.

This question is of some interest in connection with
the Lang--Trotter conjecture, which predicts that the
number of supersingular primes up to $x$ of a non-CM
elliptic curve over $\Q$ is asymptotic to a constant
multiple of $\sqrt{x}/\log x$. Although the bounds
obtained by this method are far from this order of
magnitude, we obtain the following result. Let $A=\Jac(C_t)$ and put
\[
 \pi_A(x)=\#\{p\le x:A\text{ has basic reduction at
 some prime of }k\text{ above }p\}.
\]
Write $\log_i x$ for the $i$-fold iterated logarithm
of $x$.

\begin{theorem}\label{distribution}
Under the hypotheses of Theorem~\ref{thm:main},
assume GRH for the Hecke $L$-functions of the field $L'$ from Section \ref{sec:equidistribution}.
Then
\begin{enumerate}
 \item for all sufficiently large $x$,
 $\pi_A(x)\gg\log_2 x$,
 \item for every $\epsilon>0$ and arbitrarily large
 $x$, $\pi_A(x)\ge(\log x)^{1/3-\epsilon}$.
\end{enumerate}
\end{theorem}

The CM case follows immediately from Chebotarev as in the preceding section, so assume $A$ does not have CM. Keep all the same notation as before, and additionally let $\mathcal S_0$ consist of $2,3,7$, the primes
below the places of bad reduction of $A$, the poles
of $j,j^\circ$ and the zeros of $j-c,j^\circ-c$, and fix an open interval $I\subset(-\infty,c)$ such that
one of the two norms is negative whenever
$\alpha_\ell$ or $\beta_\ell$ lies in $I$.

We first give a quantitative version of
Theorem~\ref{thm:equid-seven}, allowing the number
of prescribed splitting conditions to vary with $x$, giving us our total supply auxiliary primes.

\begin{lemma}\label{fm3}
Assume GRH. Let $p_1,\ldots,p_m$ be distinct rational
primes outside $\mathcal S_0$, each at most $64x^6$,
and suppose $2^m\le x^{1/4}$. Then there are
$\gg x/(2^m\log x)$ primes $\ell\le x$ satisfying
\begin{enumerate}
    \item $\ell\equiv31\pmod{56}$,
    \item every prime in
    $\mathcal S_0\cup\{p_1,\ldots,p_m\}$ splits
    in $\Q(\sqrt{-\ell})/\Q$,
    \item either $\alpha_\ell$ or $\beta_\ell$
    lies in $I$.
\end{enumerate}
\end{lemma}

\begin{proof}

Take $\mathcal S$ in Theorem~\ref{thm:equid-seven}
to be $(\mathcal S_0\cup\{p_1,\ldots,p_m\})
\setminus\{2,7\}$. As in its proof,
we wish to count primes $\mathfrak p$ of $L'$ of
absolute degree one and norm at most $x$ satisfying $ \sigma_{NA}(\tau(\mathfrak p))=\xi$ and $ \sigma_A(\tau(\mathfrak p))\in V,$ where $\xi=(31,\mathbf{1}_{\mathcal S})$ and
$V\subset S^1$ is a fixed open arc corresponding
to $I$. Recall that $\xi\in H:=\sigma_{NA}(J_{L'})$
by Lemma~\ref{lem:finite-image-seven} and that
$\#H\ll2^m$, since $\mathcal S_0$ is fixed.

For $n\in\Z$, consider the sum
\[
 S_n(x)=
 \sum_{\substack{\Nm\mathfrak p\le x\\
 \sigma_{NA}(\tau(\mathfrak p))=\xi}}
 \sigma_A(\tau(\mathfrak p))^n\log\Nm\mathfrak p,
\]
where throughout we omit the primes above
$\mathcal S\cup\{2,7\}$. We show that
$S_0(x)\sim x/\#H$ and $S_n(x)=o(S_0(x))$ for
each fixed $n\ne0$, so that by Weyl's criterion
the values $\sigma_A(\tau(\mathfrak p))$ for the
primes in the above sum are equidistributed in
$S^1$ with weights $\log\Nm\mathfrak p$.

By orthogonality of characters,
\[
 S_n(x)=\frac1{\#H}\sum_{\chi:H\to S^1}
 \overline{\chi(\xi)}
 \sum_{\Nm\mathfrak p\le x}
 \sigma_A(\tau(\mathfrak p))^n
 \chi(\sigma_{NA}(\tau(\mathfrak p)))
 \log\Nm\mathfrak p.
\]
To estimate the inner sum, observe that
$\omega=\sigma_A^n(\chi\circ\sigma_{NA})$
is a Hecke character of $L'$. Moreover, since
$\sigma(J_{L'}^0)=S^1\times H$ by the proof of
Theorem~\ref{thm:equid-seven}, $\omega$ is trivial
on $J_{L'}^0$ if and only if $n=0$ and $\chi=1$.

By \cite[Theorem~5.15]{IK}, under GRH we have
\[
 \psi(\omega,x)=r_\omega x+
 O(x^{1/2}\log x\log(x^8q(\omega))),
\]
where $q(\omega)$ is the analytic conductor and
$r_\omega$ is the order of the pole of $L(s,\omega)$
at $s=1$. Here Ramanujan--Petersson holds since
$\omega$ is unitary. For the trivial character,
$L(s,\omega)=\zeta_{L'}(s)$ has a simple pole at
$s=1$; otherwise, $L(s,\omega)$ is holomorphic
there.

Recall that the conductors of the Artin characters
for $\Q(\zeta_{56})$ and $\Q(\sqrt p)$ divide
$56$ and $4p$, respectively. Thus by the definition
of $\sigma_{NA}$, the finite conductor of
$\chi\circ\sigma_{NA}$ divides
$\left(56\prod_{p\in\mathcal S}p\right)\OO_{L'}$.
Since $\sigma_A^n$ is fixed for each $n$, we have
\[
 \log q(\omega)\ll_n1+\sum_{i=1}^m\log p_i
 \ll_n(\log x)^2
\]
by our assumptions on $p_i$ and $m$.

Omitting the contribution of higher prime powers
and the excluded primes, we therefore obtain
\[
 S_n(x)=
 \begin{cases}
 \displaystyle\frac{x}{\#H}
 +O(x^{1/2}(\log x)^3)&\text{if }n=0,\\
 O_n(x^{1/2}(\log x)^3)&\text{if }n\ne0,
 \end{cases}
\]
since only the trivial character contributes a
main term when $n=0$, and none does when $n\ne0$.
As $\#H\ll2^m\le x^{1/4}$, it follows that
$S_0(x)\sim x/\#H$ and, for each fixed $n\ne0$,
\[
 \frac{S_n(x)}{S_0(x)}
 \ll_n\frac{(\log x)^3}{x^{1/4}}\longrightarrow0
\]
uniformly in $p_1,\ldots,p_m$. Thus by Weyl's criterion,
\[
 \sum_{\substack{\Nm\mathfrak p\le x\\
 \sigma_{NA}(\tau(\mathfrak p))=\xi\\
 \sigma_A(\tau(\mathfrak p))\in V}}
 \log\Nm\mathfrak p
 \sim\mu(V)S_0(x)\gg\frac{x}{2^m},
\]
where $\mu(V)>0$ denotes the normalized length
of $V$. Since each summand is at most $\log x$,
there are $\gg x/(2^m\log x)$ such primes.
The same holds upon restricting to primes of
absolute degree one, since there are $O(x^{1/2})$
primes of higher degree.

As in the proof of Theorem~\ref{thm:equid-seven},
the norm of each such degree-one prime satisfies
(1)--(3). Since at most $[L':\Q]$ primes lie above
any rational prime, the result follows.
\end{proof}

For each auxiliary prime $\ell$ given by
Lemma~\ref{fm3}, the proof of Theorem~\ref{thm:main}
produces a prime of basic reduction. To determine
how many distinct primes we obtain in this way,
we bound the characteristic in which two CM points
corresponding to distinct auxiliary primes can
have the same reduction.

\begin{lemma}\label{fm4}
Let $\ell_1,\ell_2$ be distinct primes congruent
to $31$ modulo $56$. Suppose that a point of
$\widetilde Z(\ell_1)$ and a point of
$\widetilde Z(\ell_2)$ have the same geometric
reduction on $\mathrm{Sh}$ in characteristic
$p\nmid42$. Then $ p\le(4\ell_1\ell_2)^3.$
\end{lemma}

\begin{proof}
We adapt the proof of Kaneko,
as cited in \cite[Lemma~4]{FM}.
Let $\overline A$ denote the common reduction.
By Definition~\ref{def:cycles-seven}, there exist
$s_1,s_2\in\End_{\OF}(\overline A)$ satisfying
$s_i^2=-\ell_i$ and $s_i^\dagger=-s_i$.

Put $a=s_1s_2+(s_1s_2)^\dagger=s_1s_2+s_2s_1$.
Since $s_i^2=-\ell_i$, we see that $a$ commutes
with both $s_1$ and $s_2$. Thus, as
$[F(s_i):\Q]=2\dim\overline A$, by
\cite[Corollary~7.4]{Milne} we have
$a\in F(s_1)\cap F(s_2)=F$.
Indeed, the two quadratic extensions are distinct
since $\ell_1/\ell_2$ has odd valuation at
$(\ell_1)$. Moreover, $a$ is integral and fixed
by the Rosati involution, so $a\in\OFz$.

Now put $b=s_1s_2-s_2s_1$. A direct computation gives
\[
 b^\dagger b=-b^2=4\ell_1\ell_2-a^2.
\]
This is nonzero since $F_0$ has odd degree over
$\Q$. Furthermore, by positivity of the Rosati
involution applied to $cb$ for $c\in F_0^\times$,
we have
$\Tr_{F_0/\Q}(c^2(4\ell_1\ell_2-a^2))>0$.
Thus $4\ell_1\ell_2-a^2$ is totally positive by
weak approximation.

Finally, by the signature of the $\OF$-action,
there is a one-dimensional eigenspace in the
space of regular differentials on $\overline A$.
Since $s_1$ and $s_2$ commute with the $\OF$-action,
they act by scalars on this eigenspace. Thus $b$
acts by zero, so $4\ell_1\ell_2-a^2$ is divisible
by a prime of $F_0$ above $p$. Hence
\[
 p\le\Nm_{F_0/\Q}(4\ell_1\ell_2-a^2)
 \le(4\ell_1\ell_2)^3. \qedhere
\]
\end{proof}

We next bound the size of the primes produced
in the proof of Theorem~\ref{thm:main}, using
the height and degree bounds for CM points of
Pila and Tsimerman \cite{PT}.

\begin{lemma}\label{fm5}
Suppose that $j$ and the $J$-coordinate of a
point of $\widetilde Z(\ell)$ have the same
reduction at a prime above $p\notin\mathcal S_0$.
Then for every $\epsilon>0$, $\log p\ll_\epsilon\ell^{3+\epsilon}.$
\end{lemma}

\begin{proof}
Let $\beta$ denote the $J$-coordinate of the
CM point. Since $A$ does not have CM, $j\ne\beta$.
As $j$ and $\beta$ have the same reduction at
a prime above $p$, by the definition of the
absolute logarithmic Weil height,
\[
 \log p\le [K(\beta):\Q]h((j-\beta)^{-1})
 \le [K:\Q][\Q(\beta):\Q]
 \bigl(h(j)+h(\beta)+\log2\bigr).
\]
Recall that $E=F(\sqrt{-\ell})$. Since $F$ and
$\Q(\sqrt{-\ell})$ have coprime discriminants,
$|\mathrm{disc}(E)|=7^{10}\ell^6$.
Moreover, $[\OO_E:\OF[\sqrt{-\ell}]]=2^6$,
so the discriminant of either CM order is
$O(\ell^6)$ in absolute value. Thus by \cite[Proposition~5.1(1),(3)]{PT},
\[
 h(\beta)\ll_\epsilon\ell^{\epsilon/2},
 \qquad
 [\Q(\beta):\Q]\ll_\epsilon\ell^{3+\epsilon/2}.
\]
Substituting these estimates in the above
inequality gives the result.
\end{proof}

We now follow the argument of Fouvry and Murty
\cite{FM}. Either there are already sufficiently
many primes of basic reduction below $64x^6$,
or we may exclude all of them in Lemma~\ref{fm3}.
In the latter case, Lemma~\ref{fm4} ensures that
distinct auxiliary primes give distinct primes
of basic reduction of $k$, whose sizes are
bounded by Lemma~\ref{fm5}.

\begin{proof}[Proof of Theorem~\ref{distribution}]
Let $p_1,\ldots,p_m$ be the rational primes outside
$\mathcal S_0$ counted by $\pi_A(64x^6)$. We first show that for any $\epsilon>0$, if
$2^m\le x^{1/4}$, then
\begin{equation}\label{alternative}
 \pi_A(\exp(x^{3+\epsilon}))
 \gg_\epsilon\frac{x}{2^m\log x}.
\end{equation}
Indeed, for each prime $\ell\le x$ given by
Lemma~\ref{fm3}, the proof of Theorem~\ref{thm:main}
with $\mathcal S=\mathcal S_0\cup\{p_1,\ldots,p_m\}$
gives a prime $\mathfrak p_\ell$ of $k$ above
some $p\notin\mathcal S$ at which $j$ has the
same reduction as the $J$-coordinate of a point
of $\widetilde Z(\ell)$. In particular, $A$
has basic reduction at $\mathfrak p_\ell$.

By our choice of $\mathcal S$ and Lemma~\ref{fm5},
for all sufficiently large $x$,
\[
 64x^6<p\le\exp(Cx^{3+\epsilon/2})
 \le\exp(x^{3+\epsilon}).
\]
Moreover, the primes $\mathfrak p_\ell$ are distinct.
Indeed, if $\mathfrak p_{\ell_1}=\mathfrak p_{\ell_2}$
for distinct $\ell_1,\ell_2\le x$, then by
Lemma~\ref{fm4},
$p\le(4\ell_1\ell_2)^3\le64x^6$, a contradiction.
Since at most $[k:\Q]$ primes of $k$ lie above any
rational prime, \eqref{alternative} follows from
Lemma~\ref{fm3}.

For (1), taking $\epsilon=1$ in \eqref{alternative}
gives $\pi_A(\exp(x^4))\gg\log x$ if $2^m\le x^{1/4}$.
Otherwise,
\[
 \pi_A(\exp(x^4))\ge\pi_A(64x^6)
 \ge m>\frac{\log x}{4\log2}.
\]
Replacing $x$ by $(\log x)^{1/4}$ gives (1).

For (2), if $\pi_A(x)\gg\log x$ for all
sufficiently large $x$, there is nothing to prove.
Otherwise, there is a sequence $x\to\infty$
along which $\pi_A(64x^6)=o(\log x)$.
Thus $2^m=x^{o(1)}$, so by \eqref{alternative},
\[
 \pi_A(\exp(x^{3+\epsilon}))
 \ge x^{1-o(1)}
 =(\log(\exp(x^{3+\epsilon})))^{1/(3+\epsilon)-o(1)}.
\]
Since $1/(3+\epsilon)>1/3-\epsilon$, this proves (2).
\end{proof}

\subsection*{Acknowledgements}
The author would like to express his gratitude to his mentor, Professor Elena Mantovan, for suggesting this problem, for comments on an earlier draft, and for many insightful conversations. This work was supported by a Hannah Bradley SURF Fellowship. The author was also partially supported by his mentor's NSF grant DMS-22-00694.

\medskip
\noindent\textbf{AI use disclosure.} An LLM was used for copyediting, auditing the paper, and to generate SageMath code verifying the results in Lemma \ref{lem:L-arithmetic}. The mathematical ideas and arguments were developed without the use of AI tools; indeed, the proof strategy comes largely from \cite{LMPT}. The author takes full responsibility for the accuracy and content of the paper.

\bibliography{bib}
\bibliographystyle{amsalpha}
\end{document}